\documentclass[10pt,letterpaper]{article}
\usepackage[leqno]{amsmath}
\usepackage{amsfonts,amssymb,amsthm,mathtools,graphicx,booktabs,array,xurl,needspace}
\usepackage[hidelinks]{hyperref}

\allowdisplaybreaks[1]
\newtheorem{theorem}{Theorem}[section]
\newtheorem{lemma}[theorem]{Lemma}
\newtheorem{proposition}[theorem]{Proposition}
\newtheorem{corollary}[theorem]{Corollary}
\theoremstyle{definition}
\newtheorem{definition}[theorem]{Definition}
\newtheorem{remark}[theorem]{Remark}
\numberwithin{equation}{section}

\makeatletter
\renewcommand{\@fnsymbol}[1]{\ensuremath{%
  \ifcase#1\or *\or \dagger\or \ddagger\or \mathsection\or
  \mathparagraph\or \|\or **\or \dagger\dagger\or
  \ddagger\ddagger\else\@ctrerr\fi}}
\makeatother

\title{\bfseries Exact sampling thresholds for a scalar linear system with
Brownian feedback based on discrete observations}
\author{%
  Zhexin Wen\thanks{School of Mathematics and Statistics, HNP-LAMA, Central South University, Changsha 410083, P.R. China (\mbox{\href{mailto:zxwenmath@csu.edu.cn}{zxwenmath@csu.edu.cn}}).}
  \and
  Xuerong Mao\thanks{Department of Mathematics and Statistics, University of Strathclyde, Glasgow G1 1XH, UK 
  (\mbox{\href{mailto:x.mao@strath.ac.uk}{x.mao@strath.ac.uk}}).}
  \and
  Yuanyuan Liu\thanks{School of Mathematics and Statistics, HNP-LAMA, Central South University, Changsha 410083, P.R. China (\mbox{\href{mailto:liuyy@csu.edu.cn}{liuyy@csu.edu.cn}}).}
  \and
  Huacheng Zhou\thanks{School of Mathematics and Statistics, HNP-LAMA, Central South University, Changsha 410083, P.R. China (\mbox{\href{mailto:hczhou@amss.ac.cn}{hczhou@amss.ac.cn}}).}
}
\date{}
\hypersetup{
 pdftitle={Exact sampling thresholds for a scalar linear system with Brownian feedback based on discrete observations},
 pdfauthor={Zhexin Wen, Yuanyuan Liu, Xuerong Mao, Huacheng Zhou},
 pdfsubject={Exact fractional-moment and almost-sure sampling thresholds}
}
\begin{document}
\maketitle

\begin{abstract}
In this paper, we are concerned with the stabilization of an unstable scalar linear system 
by Brownian feedback based on discrete-time observations. 
A primary objective is to ascertain the maximum admissible sampling period that preserves exponential stability. 
To this end, necessary and sufficient conditions are first established for both $p$th-moment and almost sure exponential stability. 
Subsequently, by exploiting Gaussian heat-kernel identities and positive integrating factors, 
it is shown that, under suitable conditions on the system coefficients, 
the set of admissible sampling periods for each stability criterion constitutes an interval with a unique positive threshold. 
These sharp thresholds are explicitly characterized via hypergeometric functions, 
which in turn determine the infimum of the long-run average sampling cost. 
Furthermore, the dependence of the moment threshold on the moment order is analyzed, 
revealing its asymptotic behavior as the order tends to zero. 
Analytically, the exact moment threshold is proven to provide a strict improvement 
over Mao's polynomial sufficient bound within the strict moment dissipation regime. 
Finally, numerical examples are provided to corroborate the theoretical findings and quantify the enlargement of the admissible sampling periods.
\end{abstract}



\section{Introduction}\label{sec:intro}

\ \ \ Multiplicative noise can stabilize an outward deterministic drift.
For the continuously observed scalar equation $dX_t=bX_t\,dt+\sigma X_t\,dB_t$,
the upper sample exponent is $b-\sigma^2/2$,
whereas the $p$th absolute-moment exponent is $pb+p(p-1)\sigma^2/2$.
The stability notion therefore matters: the mean still grows when $b>0$.
Classical antecedents include Arnold, Crauel, and Wihstutz \cite{Arnold1983}, Mao \cite{Mao1994}, and Appleby, Mao, and Rodkina \cite{Appleby2008}.

Small positive moments also occur in stability analysis of numerical SDE methods.
Higham, Mao, and Yuan \cite{HighamMaoYuan2007} and Mao \cite{Mao2015} establish
small-step stability results under their respective growth and regularity hypotheses.
Discrete-observation feedback for hybrid systems is developed in \cite{Mao2013,Mao2014,You2015},
and event-triggered feedback is related to robust stochastic stability in \cite{LiuMao2026}.
These general frameworks need not have an explicit transition law.

The closest starting point is Mao \cite{Mao2016},
who considers exactly the scalar held-control model studied below.
Its equations (2.14)--(2.16) in \cite{Mao2016} already give the Gaussian
one-step multiplier and the exact moment recurrence.
The subsequent polynomial majorant gives a sufficient observation interval.
We retain that attribution: neither the scalar model nor the recurrence is introduced here.
Higham \cite[section~5]{Higham2000} and Higham, Mao, and Yuan \cite[section~4]{HighamMaoYuan2007}
also use multiplicative iteration in numerical stability.
The Euler--Maruyama one-step multiplier $1+bh+\sigma\sqrt h\,N$ belongs to a different family from the exact multiplier studied here.

Further related work includes Dong \cite{Dong2018}, which treats nonautonomous
and hybrid systems with sufficiently small observation intervals.
Zhao and Deng \cite{ZhaoDeng2022}
study necessary and sufficient stability conditions for stochastic systems with discrete-time feedback,
including relations between continuous-time systems and their regular skeleton sequences.
Continuous--discrete stability equivalence is thus already  established background.
The recent preprint \cite{Sun2026} concerns high-probability stabilization of general
nonlinear systems under local assumptions. The scalar Gaussian calculation here does not extend automatically to that setting.

We consider
\begin{equation}\label{eq:model}
 dX_t=bX_t\,dt+\sigma\widehat X_t\,dB_t,\qquad
 \widehat X_t=X_{k\tau}\quad(k\tau<t\leq(k+1)\tau),\qquad X_0=x_0.
\end{equation}
Here $b>0$, $\sigma\ne0$, $\tau>0$, and $x_0\in\mathbb R$ is deterministic.
Fix a complete probability space carrying a filtration $(\mathcal F_t)_{t\geq0}$
that satisfies the usual conditions, together with a real standard Brownian motion $B$
relative to that filtration. Set $\widehat X_0=x_0$. The held process is predictable.
Changing its values at deterministic observation times leaves the stochastic integral unchanged.
The drift is evaluated at the current state. The pair $(b,\sigma)$ remains fixed as $\tau$ varies.

Three established analytical inputs must be distinguished from the boundary analysis.
First, the folded normal distribution is classical \cite{Leone1961}.
Its real absolute-moment formula appears explicitly in Winkelbauer \cite[eq.~(17)]{Winkelbauer2012}.
Characteristic-function moment identities are treated in \cite{Brown1972,Pinelis2018}.
Second, the expected logarithm follows by differentiating the Gaussian absolute moment
formula \cite[Appedix E.2, Lemma 2.3]{Johansson2020}.
The relation between small moments and sample exponents has classical
antecedents \cite{Arnold1984,ArnoldOeljeklausPardoux1986}.
Third, Gaussian differentiation for singular integrands is covered
by the distributional version of Price's theorem \cite{Voigtlaender2021}.

The aim is to replace this sufficient bound by an exact characterization.
The main contributions are as follows.
First, by combining the Gaussian interval representation with moment recursions,
the strong law, and estimates between observations,
we derive necessary and sufficient conditions for continuous-time $p$th-moment
and almost-sure exponential stability (Theorem~\ref{thm:criteria}).
Second, using Gaussian heat-kernel identities, endpoint expansions, and positive integrating factors,
we prove that the stability sets are exactly the intervals $(0,\tau_p^*)$, for $0<p<1$ with $(1-p)\sigma^2\geq2b$,
and $(0,\tau_{\mathrm{as}}^*)$, for $\sigma^2>2b$
(Theorem~\ref{thm:momentboundary}, Corollary~\ref{cor:critical}, and Theorem~\ref{thm:asboundary}).
Section~\ref{sec:boundaries} also establishes threshold ordering, dependence on the moment order, and a small-order expansion.

The hypergeometric representations and explicit series remainders yield
a terminating procedure for computing these sharp sampling upper bounds
to any prescribed accuracy (Section~\ref{sec:computation}).
For a fixed cost $c_{\mathrm{obs}}>0$ per observation, the infimum of the long-run
average sampling cost is $c_{\mathrm{obs}}/\tau^*$,
where $\tau^*$ is the relevant threshold.
Certified stable periods yield costs approaching this value from above,
as shown in \eqref{eq:sampling-cost}--\eqref{eq:cost-enclosure}.
Each threshold is the supremum of the admissible periods and is not attained,
because the relevant exponent vanishes exactly at the endpoint.

Finally, Section~\ref{sec:mao} proves a strict improvement
over the scalar polynomial sufficient rule of Mao \cite{Mao2016} in the strict moment dissipation regime.
Section~\ref{sec:computation} certifies this separation:
for $b=0.02$, $\sigma=0.6296$, and $p=0.4$, the exact threshold exceeds Mao's sufficient bound
by a certified factor larger than $14.421209$, as \eqref{eq:improvement-ratio} records.

Thus the exact criterion permits substantially less frequent observations for this system.
The analysis concerns the scalar model \eqref{eq:model} with fixed drift and gain.

The remainder of the paper is organized as follows.
Section~\ref{sec:gaussian} introduces the stability notions,
constructs the Gaussian interval solution, and collects
the required special-function formulas.
Section~\ref{sec:criteria} establishes exact continuous-time moment
and almost-sure stability criteria.
Section~\ref{sec:boundaries} proves the global structure and ordering
of the sampling thresholds.
Section~\ref{sec:mao} compares the exact moment interval with Mao's sufficient rule
and explains the role of the prescribed moment order.
Section~\ref{sec:computation} develops certified
evaluation and numerical examples,
and Section~\ref{sec:conclusion} concludes the paper.

\textbf{Notation:}
$\partial_z=\frac{\partial}{\partial z}$, $\partial_x=\frac{\partial}{\partial x}$, $\partial_r=\frac{\partial}{\partial r}$,
$\partial_{uu}=\frac{\partial^2}{\partial u^2}$,
$\partial_{xx}=\frac{\partial^2}{\partial x^2}$.

\section{Preliminaries: exact interval solutions and Gaussian moments}
\label{sec:gaussian}
\subsection{Stability notions and Gaussian interval multipliers}\label{subsec:solution}
\begin{definition}\label{def:stability}
For a fixed $\tau$, the zero solution is exponentially stable in the $p$th moment,
$p>0$, if some $C,c>0$, independent of $x_0$ and $t$, satisfy
\begin{equation}\label{eq:momentdef}
 \mathbb E|X_t|^p\leq C|x_0|^p e^{-ct}\qquad(t\geq0,\ x_0\in\mathbb R).
\end{equation}
It is almost surely exponentially stable if, for each $x_0\ne0$,
\begin{equation}\label{eq:asdef}
 \limsup_{t\to\infty}t^{-1}\log|X_t|<0\qquad\hbox{almost surely}.
\end{equation}
We use the extended-real convention $\log0=-\infty$ in pathwise statements.
\end{definition}

Put $t_k=k\tau$ and $B_s^{(k)}=B_{t_k+s}-B_{t_k}$, with $\mathcal F_t=\sigma(B_u:0\leq u\leq t)$ augmented by the null sets.
\begin{proposition}\label{prop:multiplier}
Equation \eqref{eq:model} has a unique global continuous strong solution. For $0\leq s\leq\tau$,
\begin{equation}\label{eq:interval}
 X_{t_k+s}=X_{t_k}F_s^{(k)},\qquad
 F_s^{(k)}=e^{bs}\left(1+\sigma\int_0^s e^{-bu}\,dB_u^{(k)}\right).
\end{equation}
The random continuous functions $F^{(k)}$ on $[0,\tau]$ are independent and identically distributed.
$F^{(k)}$ is also independent of $\mathcal F_{t_k}$.
For every $k$ and $s\in [0,\tau]$,
$F^{(k)}_s$ has the same probability distribution as $F_s$ defined by
\begin{equation}\label{eq:gaussianlaw}
 F_s\overset d=\mu_s+\sqrt{v_s}N,\qquad
 \mu_s=e^{bs},\quad v_s=\frac{\sigma^2}{2b}(e^{2bs}-1),\quad N\sim N(0,1).
\end{equation}
Since $b>0$ and $\sigma\ne0$, one has $v_s>0$ whenever $s>0$, so that $F_s$ is
nondegenerate. The closed form for $v_s$ presumes $b>0$, as assumed in the model.
\end{proposition}
\begin{proof}
The proof  is standard.
For the completeness of the paper, we defer it to the appendix \ref{proof:Prop2.2}.
\end{proof}

For $p>0$, define
\begin{equation}\label{eq:factors}
 q_p(s)=\mathbb E|F_s|^p,\quad 
 \ell(s)=\mathbb E\log|F_s|\quad(s\geq0).
\end{equation}
Both definitions are literal at $s=0$, where $F_0=1$, so $q_p(0)=1$ and $\ell(0)=0$.
Finiteness of $\ell$, and its differentiability, are established in Lemma~\ref{lem:log}.

\subsection{Kummer identities}\label{subsec:kummer}
These identities link the Gaussian series with the closed forms of the next subsection, and they are used again in Sections~3--6.

Write $(a)_0=1$, $(a)_n=\prod_{j=0}^{n-1}(a+j)$, and, for real $c\notin\{0,-1,-2,\ldots\}$,
\begin{equation}\label{eq:Mdef}
 M(a;c;\xi)={}_1F_1(a;c;\xi)
 =\sum_{n=0}^\infty\frac{(a)_n\xi^n}{(c)_n n!}.
\end{equation}
We use the normalization $\Gamma(a)=\int_0^\infty t^{a-1}e^{-t}\,dt$ for $a>0$,
its recurrence, and $\Gamma(1/2)=\sqrt\pi$. These conventions agree with \cite[sections~5, 13]{DLMF}.
\begin{lemma}\label{lem:kummer}
For $c\notin\{0,-1,-2,\ldots\}$ and every $a\in\mathbb C$,
the series in \eqref{eq:Mdef} converges for every $\xi\in\mathbb C$, and its sum satisfies
\begin{align}
 \xi M''(a;c;\xi)+(c-\xi)M'(a;c;\xi)-aM(a;c;\xi)&=0,\label{eq:kummerode}\\
 \partial_\xi M(a;c;\xi)&=\frac acM(a+1;c+1;\xi),\label{eq:kummerder}\\
 M(a;c;\xi)&=e^\xi M(c-a;c;-\xi).\label{eq:kummertrans}
\end{align}
\end{lemma}
\begin{proof}
With $c$ as in the statement, on a compact set in $\mathbb C^2$,
choose $A>\sup|a|$ and $R>\sup|\xi|$. Since $|(a)_n|\leq(A)_n$,
the series \eqref{eq:Mdef} is dominated there by the series with terms $(A)_nR^n/(|(c)_n|n!)$,
whose ratio of successive terms $(A+n)R/(|c+n|(n+1))$ tends to zero, hence converges uniformly there,
so $M$ is holomorphic in $(a,\xi)$ jointly and may be differentiated term by term in either variable.

With $\alpha_n=(a)_n/((c)_n n!)$, the shifts $(a)_{n+1}=(a+n)(a)_n$ and $(c)_{n+1}=(c+n)(c)_n$, together with $(n+1)!=(n+1)n!$, give
\begin{equation}\label{eq:two-identities-al}
 (n+1)(n+c)\alpha_{n+1}=(n+a)\alpha_n,
 \qquad
 (n+1)\alpha_{n+1}
 =\frac ac\,\frac{(a+1)_n}{(c+1)_n n!},
\end{equation}
where the second identity also uses $(a)_{n+1}=a(a+1)_n$ and $(c)_{n+1}=c(c+1)_n$.

For \eqref{eq:kummerode}, the coefficients of $\xi^n$ in $\xi M''$, $cM'$,
$-\xi M'$ and $-aM$ are $(n+1)n\alpha_{n+1}$, $c(n+1)\alpha_{n+1}$, $-n\alpha_n$
and $-a\alpha_n$, so the left side has coefficient $(n+1)(n+c)\alpha_{n+1}-(n+a)\alpha_n$,
which vanishes by the first identity of \eqref{eq:two-identities-al}.
For \eqref{eq:kummerder}, the coefficient of $\xi^n$ in $\partial_\xi M$ is $(n+1)\alpha_{n+1}$,
which the second identity identifies with $\frac ac\frac{(a+1)_n}{(c+1)_nn!}$, the coefficient of $\xi^n$ in $\frac acM(a+1;c+1;\xi)$.

For \eqref{eq:kummertrans}, apply \eqref{eq:kummerode} with $(a,c,\xi)$ replaced by $(c-a,c,-\xi)$.
For $v(\xi)=M(c-a;c;-\xi)$ this gives $v'(\xi)=-M'(c-a;c;-\xi)$ and $v''(\xi)=M''(c-a;c;-\xi)$, so
\[
 \xi v''(\xi)+(c+\xi)v'(\xi)+(c-a)v(\xi)=0.
\]
For $w(\xi)=e^\xi v(\xi)$ we have $w'(\xi)=e^\xi(v(\xi)+v'(\xi))$ and $w''(\xi)=e^\xi(v(\xi)+2v'(\xi)+v''(\xi))$, hence
\[
 \xi w''(\xi)+(c-\xi)w'(\xi)-aw(\xi)
 =e^\xi\{\xi v''(\xi)+(c+\xi)v'(\xi)+(c-a)v(\xi)\}=0,
\]
so $w$ satisfies \eqref{eq:kummerode} with parameters $(a,c)$.

Let $u=\sum_{n\geq0}u_n\xi^n$ be the difference of the two sides of \eqref{eq:kummertrans},
which is holomorphic on $\mathbb C$ and vanishes at $\xi=0$. Since $u$ also satisfies \eqref{eq:kummerode},
its coefficients obey $(n+1)(n+c)u_{n+1}=(n+a)u_n$, and $c+n\neq0$ for every $n\geq0$.
From $u_0=0$ we get $u_1=\frac ac u_0=0$, then $u_n=0$ for every $n$ by induction.
This proves $u\equiv0$ and thus \eqref{eq:kummertrans} holds.
\end{proof}

\subsection{Gaussian absolute moments and logarithmic expectations}\label{subsec:momentslog}
The next identity is classical \cite[Equation (17)]{Winkelbauer2012}.
It is restated with proof, since the range $r>-1$, the normalization, and the sign structure of the series are used below.
\begin{lemma}\label{thm:gaussian}
Let $Y=\mu+dN$, where $\mu\in\mathbb R$, $d>0$, and $N$ is standard normal. For $r>-1$, set $a_r=(r+1)/2$ and $\lambda=\mu^2/(2d^2)$. Then
\begin{align}
 A_r(\mu,d):=\mathbb E|Y|^r
 &=(2d^2)^{r/2}e^{-\lambda}
 \sum_{n=0}^\infty\frac{\lambda^n\Gamma(n+a_r)}{n!\Gamma(n+1/2)},\label{eq:positive}\\
 &=(2d^2)^{r/2}\frac{\Gamma((r+1)/2)}{\sqrt\pi}
 M(-r/2;1/2;-\lambda).\label{eq:absmoment}
\end{align}
The expectation $\mathbb E|Y|^r$ is finite exactly for $r>-1$ and is strictly positive in that range.
The series in \eqref{eq:positive} is nonnegative, which is what permits the one-sided enclosures of Appendix~\ref{app:certification}.
\end{lemma}
\begin{proof}
Since \eqref{eq:absmoment} is the identity in \cite[Equation (17)]{Winkelbauer2012} (that has not been published)
and we have not found the proof of \eqref{eq:positive},
for the completeness of the paper, we defer it to the appendix \ref{proof:thm:gaussian}.
\end{proof}

By Proposition~\ref{prop:multiplier}, $q_p(\tau)=A_p(\mu_\tau,\sqrt{v_\tau})$ with $\mu_\tau=e^{b\tau}$ and $v_\tau=\frac{\sigma^2}{2b}(e^{2b\tau}-1)$. Since
\[
 \lambda_\tau=\frac{\mu_\tau^2}{2v_\tau}=\frac{be^{2b\tau}}{\sigma^2(e^{2b\tau}-1)}=\frac{b}{\sigma^2(1-e^{-2b\tau})},
\]
substitution in \eqref{eq:absmoment} gives
\begin{equation}\label{eq:qexplicit}
 q_p(\tau)=(2v_\tau)^{p/2}
 \frac{\Gamma((1+p)/2)}{\sqrt\pi}
 M\left(-\frac p2;\frac12;-\frac{b}{\sigma^2(1-e^{-2b\tau})}\right).
\end{equation}

Formula \eqref{eq:positive} also has a chi-square reading. Since $Y/d=\mu/d+N$,
the square $(Y/d)^2$ is noncentral chi-square with one degree of freedom and
noncentrality $(\mu/d)^2=2\lambda$, twice the Poisson mean used below.
Explicitly, let $U$ have the mixture law of $(Y/d)^2$, that is,
$$
 J\sim\operatorname{Poisson}(\lambda),\qquad
 U\mid\{J=n\}\sim\chi^2_{1+2n},\qquad
 \mathbb E(U^{r/2}\mid J=n)
 =2^{r/2}\frac{\Gamma(n+a_r)}{\Gamma(n+1/2)}.
$$
The conditional moment uses $\chi^2_{1+2n}=2\,\mathrm{Gamma}(n+\frac12)$.
Then $d^r\mathbb E\,U^{r/2}$ equals the right-hand side of \eqref{eq:positive},
so $\mathbb E|Y|^r=d^r\mathbb E\,U^{r/2}$ is a moment of the nonnegative variable $U$
rather than a noninteger moment of a signed Gaussian.
In particular, for a nondegenerate real Gaussian every order $r\le-1$,
integer or not, diverges, while the fractional orders $-1<r<0$ fall inside Lemma~\ref{thm:gaussian}.

For the logarithmic formula \eqref{eq:loghyper}, define
$$
 {}_2F_2(1,1;3/2,2;\xi)
 =\sum_{j=0}^\infty
 \frac{(1)_j(1)_j}{(3/2)_j(2)_j}\frac{\xi^j}{j!}
 =\sum_{j=0}^\infty\frac{\xi^j}{(j+1)(3/2)_j}.
$$
Its successive absolute-term ratio is $|\xi|(j+1)/((j+2)(j+3/2))$,
which tends to zero, so the series converges for every complex $\xi$.

We use $\psi(1/2)=-\gamma_E-2\log2$ and the recurrence
$\psi(n+1/2)=\psi(1/2)+2\sum_{j=1}^{n}(2j-1)^{-1}$ \cite[sections~5.4--5.5]{DLMF}, which gives $\psi(n+1/2)=O(\log n)$.

\begin{lemma}\label{lem:log}
The function $r\mapsto A_r(\mu,d)$ is twice continuously differentiable near zero, and $A_0=1$. Moreover
\begin{equation}\label{eq:orderder}
 A'_0=\left.\partial_rA_r\right|_{r=0}=\mathbb E\log|Y|,
\end{equation}
so that $(\log A_r)'|_{r=0}=A'_0$.
Writing $\psi(s)=\Gamma'(s)/\Gamma(s)$, one has
\begin{align}
 \mathbb E\log|Y|
 &=\log d+\frac{\log2+\psi(1/2)}2
 +\lambda\,{}_2F_2(1,1;3/2,2;-\lambda),\label{eq:loghyper}\\
 &=\log d+\frac{\log2}2+
 \frac{e^{-\lambda}}2\sum_{n=0}^\infty\frac{\lambda^n}{n!}\psi(n+1/2).
 \label{eq:logpoisson}
\end{align}
\end{lemma}
\begin{proof}
Fix $0<\eta<1$. For $|r|\leq\eta$ and $0<|y|\leq1$, the derivatives in $r$,
up to order two, of $|y|^r$ are bounded by $|y|^{-\eta}\bigl(1+\bigl|\log|y|\bigr|^{2}\bigr)$.
This is integrable because the substitution $y=e^{-u}$ gives an exponentially decaying integral.
Outside $[-1,1]$, replace $|y|^{-\eta}$ by $|y|^\eta$ and use the Gaussian tail.
Dominated differentiation proves \eqref{eq:orderder} and the asserted continuity. Also $A_0=1$.

For $n\geq1$, the product rule gives
$\left.\partial_r(-r/2)_n\right|_{r=0}
=-\frac12\prod_{j=1}^{n-1}j=-\frac{(n-1)!}{2}$,
and parameter differentiation of \eqref{eq:Mdef} in $a=-r/2$, permitted by the holomorphy in $a$ established in Lemma~\ref{lem:kummer}, gives
\begin{align*}
 \left.\partial_rM(-r/2;1/2;-\lambda)\right|_{r=0}
 &=-\frac12\sum_{n=1}^\infty\frac{(-\lambda)^n}{n(1/2)_n}\\
 &=\lambda\sum_{j=0}^\infty\frac{(-\lambda)^j}{(j+1)(3/2)_j}
 =\lambda\,{}_2F_2(1,1;3/2,2;-\lambda).
\end{align*}
The last step uses $n=j+1$ and $(1/2)_{j+1}=(1/2)(3/2)_j$.
The prefactor $c(r)=(2d^2)^{r/2}\Gamma((r+1)/2)/\sqrt\pi$ satisfies $c(0)=1$ and
$c'(0)=\log d+[\log2+\psi(1/2)]/2$. The product rule in \eqref{eq:absmoment} yields \eqref{eq:loghyper}.

For \eqref{eq:logpoisson} we differentiate \eqref{eq:positive} term by term at $r=0$.
The justification passes through \eqref{eq:foldedseries}: after absolute values,
the $r$-derivative of its integrand is dominated by the same integrable Gaussian
integrand times $|\log y|(y^{-\eta}+y^\eta)$,
so Tonelli and dominated differentiation carry the derivative into \eqref{eq:positive} term by term.

At zero order,
\[
 \left.\frac{\Gamma(n+a_r)}{\Gamma(n+1/2)}\right|_{r=0}=1,\qquad
 \left.\partial_r\frac{\Gamma(n+a_r)}{\Gamma(n+1/2)}\right|_{r=0}
 =\frac12\psi(n+1/2),\qquad
 \left.\partial_r(2d^2)^{r/2}\right|_{r=0}=\frac{\log(2d^2)}{2},
\]
so the $n$th term of \eqref{eq:positive} has derivative
\[
 \left.\partial_r\Big[(2d^2)^{r/2}\frac{\lambda^ne^{-\lambda}}{n!}\frac{\Gamma(n+a_r)}{\Gamma(n+1/2)}\Big]\right|_{r=0}
 =\frac{\lambda^ne^{-\lambda}}{n!}\Big[\frac{\log(2d^2)}{2}+\frac{\psi(n+1/2)}{2}\Big].
\]
Summing in $n$ and using $e^{-\lambda}\sum_{n\geq0}\lambda^n/n!=1$ and
$\frac{\log(2d^2)}{2}=\log d+\frac{\log2}{2}$ gives \eqref{eq:logpoisson}. Absolute convergence follows from $\psi(n+1/2)=\mathcal O(\log n)$.
\end{proof}

Equation \eqref{eq:loghyper} is follows by differentiating the Gaussian absolute-moment at $r=0$.
\eqref{eq:logpoisson} is the equivalent Poisson-digamma representation.
Another classical representation, for $0<r<2$, is
\[
 A_r(\mu,d)=\frac{2\Gamma(r+1)\sin(\pi r/2)}{\pi}
 \int_0^\infty\frac{1-e^{-d^2t^2/2}\cos(\mu t)}{t^{r+1}}\,dt.
\]
It follows from the cosine representation of $|y|^r$ and Tonelli \cite{Brown1972,Pinelis2018}.
The numerator is $\mathcal O(t^2)$ at zero and bounded at infinity,
which is what restricts the range to $0<r<2$.
We use the positive series \eqref{eq:positive} for certification and record this form
because its integrand stays bounded, unlike the alternating Kummer sum in \eqref{eq:absmoment}
when $\lambda$ is large.

\section{Exact continuous-time stability criteria}\label{sec:criteria}
Stability relations between continuous systems and their regular sampled sequences are studied
in \cite{ZhaoDeng2022}, and the exact multiplier recurrence for the present model already appears
in \cite{Mao2016}. A direct proof for this scalar model is included
because the exact exponents and the bound between observations are both used below.
\begin{lemma}\label{lem:maximal}
For fixed $\tau>0$, let $G_k=\sup_{0\leq s\leq\tau}|F_s^{(k)}|$.
These variables are identically distributed, $G_k\geq1$, and
\begin{equation}\label{eq:maximal}
 \mathbb E G_k^2\leq2e^{2b\tau}
 \left(1+\frac{2\sigma^2}{b}(1-e^{-2b\tau})\right)<\infty.
\end{equation}
For every $\epsilon>0$, almost surely $G_k\leq e^{\epsilon k\tau}$ for all sufficiently large $k$.
\end{lemma}
\begin{proof}
Put $M_s^{(k)}=\int_0^s e^{-bu}\,dB_u^{(k)}$. The It\^o isometry and Doob's $L^2$ inequality give
$$
 \mathbb E\sup_{0\leq s\leq\tau}|M_s^{(k)}|^2
 \leq4\mathbb E|M_\tau^{(k)}|^2
 =4\int_0^\tau e^{-2bu}\,du
 =4\frac{1-e^{-2b\tau}}{2b}.
$$
Apply $(u+v)^2\leq2u^2+2v^2$ to $G_k\leq e^{b\tau}(1+|\sigma|\sup_s|M_s^{(k)}|)$.
Continuity makes the supremum measurable by rational-time approximation.
Markov's inequality and the identical distribution give
$$
 \sum_{k\geq1}\mathbb P(G_k>e^{\epsilon k\tau})
 \leq\mathbb EG_1^2\sum_{k\geq1}e^{-2\epsilon k\tau}<\infty,
$$
The first Borel--Cantelli lemma \cite{Kallenberg2021} then gives $G_k\leq e^{\epsilon k\tau}$ for all sufficiently large $k$.
\end{proof}

\begin{theorem}\label{thm:criteria}
For $b>0$, $\sigma\ne0$, $\tau>0$, and every $p>0$,
\begin{equation}\label{eq:exactmoment}
 \mathbb E|X_{k\tau+s}|^p=|x_0|^pq_p(\tau)^kq_p(s)
 \qquad(k\geq0,\ 0\leq s<\tau).
\end{equation}
For $x_0\ne0$,
\begin{align}
 \lim_{t\to\infty}\frac1t\log\frac{\mathbb E|X_t|^p}{|x_0|^p}
 &=\frac{\log q_p(\tau)}{\tau},\label{eq:momentexponent}\\
 \limsup_{t\to\infty}\frac{\log|X_t|}{t}
 &=\frac{\ell(\tau)}{\tau}\quad\hbox{almost surely}.\label{eq:asexponent}
\end{align}
Recall that $q_p(\tau)$ and $\ell(\tau)$ were defined by \eqref{eq:factors} before.
Consequently moment exponential stability is equivalent to $q_p(\tau)<1$,
and almost-sure exponential stability is equivalent to $\ell(\tau)<0$.
Moreover, $\ell(\tau)<p^{-1}\log q_p(\tau)$.
\end{theorem}
\begin{proof}
We compute the $p$th-moment exponent from a recursion at the observation times and then read off the criterion.
Independence in Proposition~\ref{prop:multiplier} gives
\[
 \mathbb E\bigl(|X_{t_k+s}|^p\mid\mathcal F_{t_k}\bigr)
 =|X_{t_k}|^p\,\mathbb E|F_s^{(k)}|^p
 =q_p(s)|X_{t_k}|^p,\qquad0\leq s\leq\tau.
\]
The endpoint $s=\tau$ is included, and the iteration below uses it.
All required moments are finite by induction and the Gaussian law. Taking $s=\tau$ and iterating yields
$\mathbb E|X_{t_k}|^p=|x_0|^p q_p(\tau)^k$.
Substitution back into the conditional identity proves \eqref{eq:exactmoment}.

For continuity in $s$, couple the one-time laws as $\mu_s+\sqrt{v_s}N$ with a single normal variable.
On $[0,\tau]$ the integrands are dominated by $C_{p,\tau}(1+|N|^p)$,
so the dominated convergence theorem gives continuity of $q_p$, including $q_p(0)=1$.

Continuity, strict positivity, and compactness then give $0<m_{p,\tau}\leq q_p(s)\leq M_{p,\tau}<\infty$
on $[0,\tau]$, and only boundedness of $\log q_p$ there is used below.

For $t=k\tau+s$, $0\leq s<\tau$, the logarithmic identity is
\[
 \frac1t\log\frac{\mathbb E|X_t|^p}{|x_0|^p}
 =\frac{k}{t}\log q_p(\tau)+\frac{\log q_p(s)}{t},
\]
which, with $\log q_p$ bounded on $[0,\tau]$ and $k/t\to1/\tau$, gives \eqref{eq:momentexponent}.
If $q=q_p(\tau)<1$, then $k\geq t/\tau-1$ yields
\[
 \mathbb E|X_t|^p
 \leq \frac{M_{p,\tau}}q|x_0|^p
 \exp\left(\frac{\log q}{\tau}t\right).
\]
The constants are independent of $x_0$.
Conversely, \eqref{eq:momentdef} at $t=k\tau$, $x_0\ne0$,
gives $k\log q\leq\log C-ck\tau$.
Division by $k$ and passage to the limit yield $\log q\leq-c\tau<0$.

The almost-sure exponent is computed first along the observation times.
Since $X_{k\tau}=x_0\prod_{j=0}^{k-1}F_\tau^{(j)}$ by \eqref{eq:interval},
the logarithm at those times is a sum of independent identically distributed terms.

Bounded Gaussian density near zero and Gaussian tails
give $\mathbb E|\log|F_\tau||^2<\infty$: near zero integrate $|\log y|^2$,
and at infinity compare with $C(1+y^\eta)$, $0<\eta<1$,
whose moment is finite by Lemma~\ref{thm:gaussian}.
Every sampled multiplier is nonzero almost surely,
so a countable intersection gives one event on which all are.

There the strong law applies to the sum, and
\begin{equation}\label{eq:gridlimit}
 \frac{\log|X_{k\tau}|}{k\tau}
 =\frac{\log|x_0|}{k\tau}
 +\frac1{k\tau}\sum_{j=0}^{k-1}\log|F_\tau^{(j)}|
 \longrightarrow\frac{\ell(\tau)}{\tau}.
\end{equation}

To pass to every $t>0$ we intersect this event with those of Lemma~\ref{lem:maximal}
for all positive rational $\epsilon$. On the resulting probability-one event,
for each such $\epsilon$ and all sufficiently large $k$,
\[
 |X_t|\leq |X_{k\tau}|G_k\le |X_{k\tau}|e^{\epsilon k\tau}
 \qquad(k\tau\leq t\leq(k+1)\tau).
\]
With $a_k=\log|X_{k\tau}|/(k\tau)$, for $k\geq1$ we have
\[
 \frac{\log|X_t|}{t}\leq \frac{k\tau}{t}(a_k+\epsilon),\qquad
 \frac{k}{k+1}\leq\frac{k\tau}{t}\leq1.
\]
The logarithmic inequality remains valid at zeros. Equation~\eqref{eq:gridlimit} and these uniform bounds give
\[
 \limsup_{t\to\infty}\frac{\log|X_t|}{t}
 \leq\frac{\ell(\tau)}{\tau}+2\epsilon.
\]
Let rational $\epsilon\downarrow0$. The observation-time subsequence in \eqref{eq:gridlimit}
supplies the reverse inequality, which proves \eqref{eq:asexponent} also when $\ell(\tau)=0$.

The null event does not depend on $x_0$, which only adds $\log|x_0|/t\to0$.

Finally, $|F_\tau|^p$ is positive almost surely, nonconstant and integrable,
with integrable logarithm. Strict Jensen gives $p\ell(\tau)=\mathbb E\log|F_\tau|^p<\log\mathbb E|F_\tau|^p=\log q_p(\tau)$.
\end{proof}

\begin{remark}\label{rem:zeros}
A zero reached between observations does not reset the held coefficient,
which is the value at the previous observation time, and the solution can leave zero afterwards.
Hence only the limsup in \eqref{eq:asexponent} is asserted:
$\log|X_t|$ has no lower bound between observations near such a zero. At $q_p(\tau)=1$,
where the moment exponent vanishes, $\ell(\tau)<p^{-1}\log q_p(\tau)$ still gives almost-sure exponential stability.
\end{remark}

\section{Global analysis of exact sampling thresholds}\label{sec:boundaries}
\subsection{Differential identities and endpoint expansions}\label{sec:ode}
For $0<p<1$ and $z>0$, set
\begin{align}
 h_p(z)&:=\mathbb E|1+\sqrt zN|^p
 =(2z)^{p/2}\frac{\Gamma((1+p)/2)}{\sqrt\pi}
 M(-p/2;1/2;-1/(2z)),\label{eq:hdef}\\
 g(z)&:=\mathbb E\log|1+\sqrt zN|.\label{eq:gdef}
\end{align}
The classical second derivative of $|y|^p$ cannot be inserted into the expectation in \eqref{eq:hdef},
and for $\log|y|$ in \eqref{eq:gdef} the failure already occurs at the first derivative.
Indeed, from
$(\log|y|)'=\frac1y, (\log|y|)''=-\frac1{y^2}$,
a transfer of derivatives would therefore bring the exponent $p-2$ (for $h_p$)
and the exponents $-1$ and $-2$ (for $g$) into the expectation.
Write $\alpha$ for one of them, so that $-2\leq\alpha\leq-1$.
The density of $1+\sqrt zN$ has a positive lower bound $c_z$ on some interval $[-\delta,\delta]$, with $\delta\leq1$.
Since $y^{\alpha}\geq y^{-1}$ for $0<y<1$ whenever $\alpha\leq-1$, for every $\varepsilon\in(0,\delta)$
\[
 \mathbb E|1+\sqrt zN|^{\alpha}
 \geq 2c_z\int_\varepsilon^{\delta}y^{\alpha}\,dy
 \geq 2c_z\int_\varepsilon^{\delta}\frac{\mathrm dy}{y}
 =2c_z\log\frac{\delta}{\varepsilon}\longrightarrow\infty
 \quad(\varepsilon\to0^+),
\]
with equality in the second step when $\alpha=-1$.
In particular $\mathbb E|1+\sqrt zN|^{p-2}=\infty$ for $0<p<1$, and $\mathbb E|1+\sqrt zN|^{-1}=\mathbb E|1+\sqrt zN|^{-2}=\infty$.
Hence neither $p(p-1)|y|^{p-2}$ nor $-|y|^{-2}$ may be moved under the expectation sign, and for $g$ the obstruction is already present in the first derivative $1/y$.

We differentiate the Gaussian density instead.
This is consistent with the distributional Price identity \cite{Voigtlaender2021},
but the proof below uses direct domination.
A second issue concerns the order of the probability quantifiers.
For every fixed $s>0$, $F_s$ has a nondegenerate Gaussian distribution and hence $\mathbb P(F_s=0)=0$.
Nevertheless, continuity and $F_0=1$ imply
\[
 \mathbb P\{\text{there exists }s\in(0,\tau)\text{ with }F_s=0\}
 \geq\mathbb P(F_\tau<0)>0.
\]
Thus pointwise almost-sure nonvanishing does not justify simultaneous nonvanishing at all times.
Neither ordinary negative-moment differentiation nor an all-time nonvanishing assumption is used below.

For $z>0$, let $\phi_z(u)=(2\pi z)^{-1/2}e^{-u^2/(2z)}$ denote the centred Gaussian density of variance $z$.

\begin{lemma}\label{lem:heat}
Both functions $h_p(z)$ and $g(z)$ are $C^\infty$ on $(0,\infty)$ and satisfy
\begin{align}
 4z^2h_p''(z)+[(6-4p)z-2]h_p'(z)+p(p-1)h_p(z)&=0,\ z>0,\label{eq:hode}\\
 4z^2g''(z)+(6z-2)g'(z)-1&=0, \ z>0.\label{eq:gode}
\end{align}
\end{lemma}
\begin{proof}
With $\phi_z$ as above, define
\[
 u_p(x,z)=\int_{\mathbb R}|y|^p\phi_z(y-x)\,dy,\qquad
 v(x,z)=\int_{\mathbb R}\log|y|\phi_z(y-x)\,dy.
\]
Fix a compact parameter set with $|x|\leq R$ and $0<a\leq z\leq A$.
Every mixed derivative of the kernel is a polynomial in $y-x$,
with coefficients bounded on this set, times a Gaussian.
Using $(y-x)^2\geq y^2/2-R^2$ shows that its absolute value is at most $C(1+|y|^m)e^{-cy^2}$
for some $C,c>0$ and integer $m$. The product with $|y|^p$ or $|\log|y||$ is integrable.
At zero use $\int_0^1|\log y|\,dy<\infty$.

The kernel identity and dominated differentiation give
\begin{align}
 \partial_z\phi_z(u)&=\frac{u^2-z}{2z^2}\phi_z(u)
 =\tfrac12\partial_{uu}\phi_z(u),\label{eq:gaussianheat}\\
 \partial_zu_p(x,z)&=\tfrac12\partial_{xx}u_p(x,z),\qquad
 \partial_zv(x,z)=\tfrac12\partial_{xx}v(x,z).\label{eq:heatidentities}
\end{align}
Iteration on compact parameter sets proves smoothness.

For $x>0$, put $\xi=z/x^2$. The substitution $y=xw$ gives
$u_p(x,z)=x^ph_p(\xi)$ and $v(x,z)=\log x+g(\xi)$.
Since $\partial_x\xi=-2\xi/x$ and $\partial_z\xi=x^{-2}$, by the chain rule, we obtain
\begin{equation}\label{eq:chainrule}
\begin{aligned}
 \partial_zu_p(x,z)&=x^{p-2}h_p'(\xi),\;\; \partial_xu_p(x,z)=x^{p-1}\{ph_p(\xi)-2\xi h_p'(\xi)\},\\
 \partial_{xx}u_p(x,z)&=x^{p-2}\{p(p-1)h_p(\xi)+(6-4p)\xi h_p'(\xi)+4\xi^2h_p''(\xi)\},\\
 \partial_zv(x,z)&=x^{-2}g'(\xi),\;\; \partial_xv(x,z)=x^{-1}\{1-2\xi g'(\xi)\},\\
 \partial_{xx}v(x,z)&=x^{-2}\{-1+6\xi g'(\xi)+4\xi^2g''(\xi)\}.
\end{aligned}
\end{equation}
Setting $x=1$ in the heat identities \eqref{eq:heatidentities}, and using
\eqref{eq:chainrule} at $x=1$, where $\xi=x^{-2}z=z$, gives
$$
 h_p'(z)=\tfrac12[p(p-1)h_p(z)+(6-4p)zh_p'(z)+4z^2h_p''(z)],
$$
which, after multiplication by $2$ and collection of terms,
yields \eqref{eq:hode}.
The same substitution in the second identity gives
$g'(z)=\tfrac12(-1+6zg'(z)+4z^2g''(z))$, that is, \eqref{eq:gode}.

A second derivation of \eqref{eq:hode}, starting from Kummer's equation
\eqref{eq:kummerode} rather than from the heat kernel, is given in
Remark~\ref{rem:kummerode}.
\end{proof}

\begin{lemma}\label{lem:expansion}
For fixed $0<p<1$, with the continuous extensions $h_p(0)=1$ and $g(0)=0$ at the origin, one has
\begin{align}
 h_p(z)&=1+\frac{p(p-1)}2z
 +\frac{p(p-1)(p-2)(p-3)}8z^2+\mathcal O(z^3),\; \mbox{ as }z\to0,\label{eq:hexp}\\
 h_p'(z)&=\frac{p(p-1)}2
 +\frac{p(p-1)(p-2)(p-3)}4z+\mathcal O(z^2),\; \mbox{ as }z\to0,\label{eq:hdexp}\\
 g(z)&=-\tfrac12z-\tfrac34z^2+\mathcal O(z^3),\; \mbox{ as }z\to0,\label{eq:gexp}\\
 g'(z)&=-\tfrac12-\tfrac32z+\mathcal O(z^2)\; \mbox{ as }z\to0.\label{eq:gdexp}
\end{align}
\end{lemma}
\begin{proof}

Setting $x=1$ in the definitions of $u_p(x,z)$ and $v(x,z)$ in the proof of Lemma~\ref{lem:heat} gives
\[
 h_p(z)=\int_{\mathbb R}|y|^p\phi_z(y-1)\,dy,\qquad
 g(z)=\int_{\mathbb R}\log|y|\,\phi_z(y-1)\,dy .
\]
For either $f(y)=|y|^p$ or $f(y)=\log|y|$,
choose $\chi\in C_c^\infty(\mathbb R)$ that equals one on $|y-1|\leq1/4$ and zero on $|y-1|\geq1/2$.
Set $f_s=\chi f$ and $f_c=(1-\chi)f$. Then $f_s$ is smooth with support in $\{|y-1|\leq1/2\}$,
while $f_c$ vanishes on $\{|y-1|\leq1/4\}$, and $f=f_s+f_c$. Put
\[
 \Phi_s(z)=\int_{\mathbb R}f_s(y)\phi_z(y-1)\,dy,\qquad
 \Phi_c(z)=\int_{\mathbb R}f_c(y)\phi_z(y-1)\,dy,
\]
so that each of the two integrals displayed at the start of the proof equals $\Phi_s(z)+\Phi_c(z)$.
It therefore suffices to expand this sum for the two choices of $f$.
Integration by parts and the kernel identity \eqref{eq:gaussianheat} give
\begin{equation}\label{eq:Phisderiv}
 \Phi_s^{(j)}(z)=2^{-j}\int_{\mathbb R} f_s^{(2j)}(y)\phi_z(y-1)\,dy
 \quad(0\leq j\leq3).
\end{equation}
Each $\Phi_s^{(j)}$ in \eqref{eq:Phisderiv}, $0\leq j\leq3$, extends continuously to $z=0$, with limiting value $2^{-j}f^{(2j)}(1)$.
Indeed, since $\int_{\mathbb R}\phi_z(s)\,ds=1$, for every bounded continuous $g$ and every fixed $\delta>0$ one has
\[
 \Big|\int_{\mathbb R}g(y)\phi_z(y-1)\,dy-g(1)\Big|
 \le\sup_{|y-1|\leq\delta}|g(y)-g(1)|
   +2\|g\|_\infty\int_{|s|>\delta}\phi_z(s)\,ds,
\]
and $\int_{|s|>\delta}\phi_z(s)\,ds=2\int_{\delta/\sqrt z}^{\infty}\phi_1(s)\,ds$ vanishes as $z\to0$.
Applying this to $g=f_s^{(2j)}$ with $\delta=1/4$, where $f_s=f$ on $\{|y-1|\leq1/4\}$
and $f^{(2j)}$ is continuous at $1$, gives the stated limits.
In particular, $f(1)=1$ for $f(y)=|y|^p$ and $f(1)=0$ for $f(y)=\log|y|$,
 so these limits are the continuous extensions $h_p(0)=1$ and $g(0)=0$ stated in the lemma.

Taking $j=3$ in \eqref{eq:Phisderiv} gives $|\Phi_s'''(z)|\leq\|f_s^{(6)}\|_\infty/8$ for every $z>0$,
while the limits above show that $\Phi_s$, $\Phi_s'$ and $\Phi_s''$ are continuous at $z=0$.
Hence $\Phi_s\in C^3[0,1]$, and applying Taylor's theorem at $z=0$ separately to $\Phi_s$ and $\Phi_s'$ yields
\begin{align*}
 \Phi_s(z)&=f(1)+\tfrac z2f''(1)+\tfrac{z^2}8f^{(4)}(1)+\mathcal O(z^3), \; \mbox{ as }z\to0,\\
 \Phi_s'(z)&=\tfrac12f''(1)+\tfrac z4f^{(4)}(1)+\mathcal O(z^2), \; \mbox{ as }z\to0.
\end{align*}

For $\Phi_c$,
note that $|y-1|\geq1/4$ on the support of $f_c$.
For $0<z\leq1$ and $j=0,1$, direct differentiation gives
$ |\partial_z^j\phi_z(u)|
 \leq C_j z^{-1/2-2j}(1+|u|^{2j})e^{-u^2/(2z)}$ for some $C_j>0$.
On $|u|\geq1/4$, the factorization $e^{-u^2/(2z)}=e^{-u^2/(4z)}e^{-u^2/(4z)}\leq e^{-1/(64z)}e^{-u^2/4}$ therefore yields
\begin{align*}
 |\Phi_c^{(j)}(z)|
 &\leq C_jz^{-1/2-2j}e^{-1/(64z)}
 \int_{\mathbb R}|f_c(y)|(1+|y-1|^{2j})e^{-(y-1)^2/4}\,dy\\
 &=\mathcal O(z^M)\qquad\hbox{for every fixed }M>0,\quad j=0,1.
\end{align*}
The integral is finite, since $f_c$ is supported in $\{|y-1|\geq1/4\}$,
where $|y|\geq3/4$. Hence $\Phi_c$ and $\Phi_c'$ are exponentially small in $z$,
so both expansions are determined by $\Phi_s$ alone. Finally,
\[
\begin{array}{c|ccc}
 f(y),\ y\text{ near }1&f(1)&f''(1)&f^{(4)}(1)\\ \hline
 |y|^p&1&p(p-1)&p(p-1)(p-2)(p-3)\\
 \log y&0&-1&-6
\end{array}
\]
gives \eqref{eq:hexp}--\eqref{eq:gdexp}. Note that \eqref{eq:hdexp} and \eqref{eq:gdexp} are established independently, not by differentiating the formal remainders in \eqref{eq:hexp} and \eqref{eq:gexp}.
\end{proof}

\begin{remark}\label{rem:kummerode}
An independent derivation of \eqref{eq:hode} from \eqref{eq:kummerode},
which avoids the heat-kernel argument of Lemma~\ref{lem:heat}, is given below. Put
$s=p/2$, $\zeta=\zeta(z)=-1/(2z)$, and $c_p=2^{p/2}\Gamma((p+1)/2)/\sqrt\pi$. Writing
$M(\cdot):=M(-s;1/2;\cdot)$ for the Kummer function of \eqref{eq:kummerode} with
$a=-s$ and $c=1/2$, we have $h_p(z)=c_pz^sM(\zeta)$ for every $z>0$.
Since $\zeta'(z)=-\zeta/z$, we have
$$
\begin{array}{ll}
h_p'(z)&=c_pz^{s-1}\{s\,M(\zeta)-\zeta\,M'(\zeta)\},\\
 h_p''(z)&=c_pz^{s-2}\{s(s-1)M(\zeta)-2(s-1)\zeta\,M'(\zeta)+\zeta^2M''(\zeta)\},
\end{array}
$$
where $M'(\zeta)$ and $M''(\zeta)$ are the first and second derivatives of $M$ at $\zeta$.
Substitution into the left-hand side of \eqref{eq:hode} gives
\[
 4c_pz^s\zeta\{\zeta M''(\zeta)+(1/2-\zeta)M'(\zeta)+sM(\zeta)\}=0,
\]
the bracket being Kummer's equation \eqref{eq:kummerode} with $a=-s$, $c=1/2$ and $\xi=\zeta$.
This calculation checks the coefficients independently.
Lemmas~\ref{lem:heat} and \ref{lem:expansion} supply the regularity and endpoint estimates needed for the boundary proofs.
\end{remark}

\subsection{The moment stability boundary}\label{subsec:momentboundary}
Let $K:=\frac{\sigma^2}{2b}$ and set
\begin{equation}\label{eq:change}
 z(\tau)=K(1-e^{-2b\tau}),\quad
 \tau(z)=-\frac1{2b}\log(1-z/K).
\end{equation}
This is an increasing bijection from $\tau\in(0,\infty)$ onto $z\in(0,K)$, with
$\frac{\mathrm dz}{\mathrm d\tau}=2b(K-z)>0$ and $\frac{\mathrm d\tau}{\mathrm dz}=1/(2b(K-z))$.
Thus $z\to K$ if and only if $\tau\to\infty$.
The scaling $F_\tau\overset d=e^{b\tau}(1+\sqrt{z(\tau)}N)$ gives
\begin{equation}\label{eq:Qdef}
 Q_p(z):=q_p(\tau(z))=(1-z/K)^{-p/2}h_p(z).
\end{equation}

\begin{lemma}\label{lem:weighted}
For $0<p<1$, the function $Q_p$ of \eqref{eq:Qdef} is of class $C^\infty$ on $(0,K)$ and satisfies
\begin{equation}\label{eq:Qode}
4z^2Q_p''(z)+B_p(z)Q_p'(z)+C_p(z)Q_p(z)=0,\ \ \mbox{ for }z\in(0,K),
\end{equation}
where $B_p(z)=(6-4p)z-2-\frac{4pz^2}{K-z}$ and $C_p(z)=\frac{p\{K^2(p-1)+K-(K+1)z\}}{(K-z)^2}$.
Further, if $K(1-p)\geq1$, then $C_p(z)<0$ for every $z\in(0,K)$.
Under the same hypothesis, the positive integrating factor $I_p$ of \eqref{eq:Qode} on $(0,K)$,
 namely $I_p(z)=z^{3/2-p}(K-z)^p e^{1/(2z)}$, satisfies
\begin{equation}\label{eq:weighted}
 (I_pQ_p')'(z)=-\frac{I_p(z)C_p(z)Q_p(z)}{4z^2}>0.
\end{equation}
\end{lemma}
\begin{proof}
By \eqref{eq:Qdef}, $h_p(z)=W(z)Q_p(z)$ with $W(z):=(1-z/K)^{p/2}$, so that
$W'(z)/W(z)=-p/[2(K-z)]$ and $W''(z)/W(z)=p(p-2)/[4(K-z)^2]$.
Since $h_p\in C^\infty(0,\infty)$ by Lemma~\ref{lem:heat}
and $W$ is smooth and positive on $(0,K)$, also $Q_p\in C^\infty(0,K)$.
Using $h_p''(z)=W(z)Q_p''(z)+2W'(z)Q_p'(z)+W''(z)Q_p(z)$ in \eqref{eq:hode} and dividing by $W(z)$ gives
\begin{align*}
 0={}&4z^2Q_p''(z)+
 \Big(8z^2\frac{W'(z)}{W(z)}+(6-4p)z-2\Big)Q_p'(z)\\ &
 +\Big(4z^2\frac{W''(z)}{W(z)}+((6-4p)z-2)\frac{W'(z)}{W(z)}+p(p-1)\Big)Q_p(z).
\end{align*}
The first-order coefficient is $B_p(z)=(6-4p)z-2-\frac{4pz^2}{K-z}$.
For the zeroth-order coefficient $D(z)$, multiplying by $(K-z)^2/p$ gives
\begin{align*}
 \frac{(K-z)^2}{p}D(z)
 &=(p-2)z^2-((3-2p)z-1)(K-z)+(p-1)(K-z)^2\\
 &=K^2(p-1)+K-(K+1)z
 =K[1-K(1-p)]-(K+1)z,
\end{align*}
which is negative for every $z\in(0,K)$ when $K(1-p)\geq1$, since then $K[1-K(1-p)]\leq0$ while $-(K+1)z<0$.
Hence $D(z)=C_p(z)$, and $C_p(z)<0$ throughout $(0,K)$ under that hypothesis.
Since $I_p(z)>0$ and $Q_p(z)=q_p(\tau(z))>0$ on $(0,K)$, the identities
\begin{align*}
 \frac{I_p'(z)}{I_p(z)}
 &=\frac{3/2-p}{z}-\frac{p}{K-z}-\frac1{2z^2}
 =\frac{B_p(z)}{4z^2},\\
 (I_pQ_p')'(z)
 &=I_p(z)\left(Q_p''(z)+\frac{B_p(z)}{4z^2}Q_p'(z)\right)
 =-\frac{I_p(z)C_p(z)Q_p(z)}{4z^2}
\end{align*}
hold on $(0,K)$, the last equality by \eqref{eq:Qode}.
The first identity shows that $I_p$ is the integrating factor of \eqref{eq:Qode}.
When $K(1-p)\geq1$, the negativity of $C_p$ makes the second identity read $(I_pQ_p')'(z)>0$, which proves \eqref{eq:weighted}.

\end{proof}

\begin{theorem}\label{thm:momentboundary}
Suppose $b>0$, $0<p<1$, and $\Delta_p:=p({(1-p)\sigma^2}/{2}-b)>0$ (equivalently $K(1-p)>1$, that is, $p<p_{\max}:=1-1/K$).
Then $q_p$ has exactly one critical point on $(0,\infty)$, a strict minimum,
and exactly one positive solution $\tau_p^*$ of $q_p(\tau_p^*)=1$.
The root is simple, $q_p'(\tau_p^*)>0$, and
\begin{equation}\label{eq:signpattern}
 q_p(\tau)<1\quad(0<\tau<\tau_p^*),\quad
 q_p(\tau)>1\quad(\tau>\tau_p^*).
\end{equation}
Thus the entire set of exponentially $p$th-moment stable periods is $(0,\tau_p^*)$.
\end{theorem}
\begin{proof}

We first record the behavior of $Q_p$ at the endpoints $z=0$ and $z=K$.
By \eqref{eq:Qdef}, we have that $Q_p'(z)=(1-z/K)^{-p/2}h_p'(z)+p/(2K)(1-z/K)^{-p/2-1}h_p(z)$ on $(0,K)$,
while \eqref{eq:hexp}--\eqref{eq:hdexp} give, at $z=0$,
\begin{equation}\label{eq:initialQ}
 Q_p(0)=1,\quad
 Q_p'(0+)=\frac p2\left[\frac1K-(1-p)\right]<0,
\end{equation}
where the inequality is ensured by $K(1-p)>1$.
Since $Q_p'$ is continuous up to $z=0$ by \eqref{eq:hexp}--\eqref{eq:hdexp}, also $Q_p'<0$ on $(0,\delta)$ for some $\delta>0$.
Since $(a+b)^p\leq a^p+b^p$ for $a,b\geq0$ and $0<p\leq1$,
we have $|1+\sqrt zN|^p\leq1+(\sqrt K|N|)^p$ on $0<z<K$, the right-hand side being integrable in $N$.
The dominated convergence theorem, together with $\mathbb P(1+\sqrt KN=0)=0$,
then gives $h_p(z)\to h_p(K)>0$, so \eqref{eq:Qdef} yields $Q_p(z)=(1-z/K)^{-p/2}h_p(z)\to+\infty$ as $z\to K$.
Fix $a\in(0,K)$ and choose $c\in(a,K)$ with $Q_p(c)>Q_p(a)$.
The mean value theorem gives $\xi\in(a,c)$ with $Q_p'(\xi)=[Q_p(c)-Q_p(a)]/(c-a)>0$.

Next, let $J_p(z)=I_p(z)Q_p'(z)$, which is continuous and strictly increasing on $(0,K)$ by \eqref{eq:weighted},
so $Q_p'$ has at most one zero there.
Choose $r\in(0,\min\{\delta,\xi\})$.
Then $J_p(r)<0<J_p(\xi)$, and the intermediate value theorem
together with strict monotonicity gives a unique $z_m\in(r,\xi)$ with $J_p(z_m)=0$,
which is the only critical point of $Q_p$ in $(0,K)$.
Since $I_p>0$ and $J_p$ is strictly increasing with $J_p(z_m)=0$,
the sign of $Q_p'(z)$ is that of $z-z_m$, while $Q_p'(z_m)=0$ in \eqref{eq:Qode} gives $Q_p''(z_m)=-C_p(z_m)Q_p(z_m)/(4z_m^2)>0$.
Only interior points of $(0,K)$ enter, and no limit of $I_p$ at $z=0$ is required.

With this sign pattern, for $0<x<z_m$, strict decrease and continuity at zero
 give $Q_p(z_m)<Q_p(x)\leq\lim_{y\to0^+}Q_p(y)=1$,
so $Q_p$ increases strictly from $Q_p(z_m)<1$ to infinity
and reaches one at exactly one $z_p^*\in(z_m,K)$, where $Q_p'(z_p^*)>0$.
By \eqref{eq:change} this point corresponds to $\tau_p^*=-(2b)^{-1}\log(1-z_p^*/K)$,
and the map carries $(0,z_p^*)$ and $(z_p^*,K)$ onto $(0,\tau_p^*)$ and $(\tau_p^*,\infty)$,
so the signs of $Q_p-1$ above become \eqref{eq:signpattern}.
The chain rule gives $q_p'(\tau_p^*)=2b(K-z_p^*)Q_p'(z_p^*)>0$,
and Theorem~\ref{thm:criteria} now proves the stability assertion.
\end{proof}

Equivalently, by \eqref{eq:Qdef} the condition $Q_p(z)=1$ amounts to $h_p(z)=(1-z/K)^{p/2}$,
so in view of \eqref{eq:hdef} the root $z_p^*$ solves
\begin{equation}\label{eq:finiteroot}
 (2z)^{p/2}\frac{\Gamma((1+p)/2)}{\sqrt\pi}
 M\left(-\frac p2;\frac12;-\frac1{2z}\right)
 =(1-z/K)^{p/2},\qquad0<z<K.
\end{equation}
The prefactor $(2z)^{p/2}$ and the argument $-1/(2z)$ both vary with $z$,
so this is not a zero condition for the Kummer function $M(-p/2;1/2;\cdot)$ alone:
the root cannot be located by counting zeros of that function. Since $Q_p(z_m)<1$, the root moreover satisfies $z_p^*>z_m$.

\begin{corollary}\label{cor:critical}
For $0<p<1$ and $K(1-p)=1$, all conclusions of Theorem~\ref{thm:momentboundary} remain valid.
Here $\Delta_p=0$, so the strict condition of that theorem \ref{thm:momentboundary} fails.
\end{corollary}
\begin{proof}

Since $K(1-p)=1$, the endpoint formula \eqref{eq:initialQ} reduces to $Q_p'(0+)=0$, so the expansion must be continued to second order. The negativity of $C_p$ and the divergence $Q_p(z)\to+\infty$ as $z\to K$ are unchanged, because Lemma~\ref{lem:weighted} requires only $K(1-p)\geq1$.
Put $a_1=p(p-1)/2$ and $a_2=p(p-1)(p-2)(p-3)/8$, the coefficients in \eqref{eq:hexp}.
Multiplying the prefactor expansion $(1-z/K)^{-p/2}=\cdots$ by that expansion gives
\begin{align*}
 (1-z/K)^{-p/2}&=1+\frac p{2K}z+\frac{p(p+2)}{8K^2}z^2+\mathcal O(z^3),\\
 Q_p(z)&=1+\left(a_1+\frac p{2K}\right)z
 +\left(a_2+\frac{p a_1}{2K}+\frac{p(p+2)}{8K^2}\right)z^2+\mathcal O(z^3).
\end{align*}
At $K=1/(1-p)$, $a_1+\frac p{2K}=0$ and the coefficient of $z^2$ equals $-\frac{p(p-1)(p-2)}4<0$,
because $p(p-1)(p-2)>0$ for $0<p<1$. Thus $Q_p(z)=1-\frac{p(p-1)(p-2)}4z^2+\mathcal O(z^3)$ near zero.
The product rule of the proof of Theorem~\ref{thm:momentboundary},
combined with \eqref{eq:hdexp}, gives the derivative expansion
\begin{equation}\label{eq:boundaryexp}
 Q_p'(z)=-\frac{p(p-1)(p-2)}2z+\mathcal O(z^2)<0
 \quad\text{for sufficiently small }z>0.
\end{equation}
With $Q_p'<0$ on $(0,\delta)$ taken from \eqref{eq:boundaryexp},
the weighted-derivative and level-crossing argument of Theorem~\ref{thm:momentboundary} applies unchanged.
\end{proof}

\begin{remark}\label{rem:normalization}
At $\tau=\tau_p^*$, \eqref{eq:exactmoment} gives $\mathbb E|X_{k\tau}|^p=|x_0|^p$.
More generally, $\mathbb E|X_{k\tau+s}|^p=|x_0|^p q_p(s)$ for $0\le s<\tau$.
Thus $q_p(\tau)=1$ concerns the normalized one-step multiplier.
An observation-time state moment equals one only if $|x_0|=1$.
The boundary has zero moment exponent, so it is the supremum of the admissible periods and is not attained.
The zero-period extension $q_p(0)=1$ is distinct from the positive root.
\end{remark}

\subsection{The almost-sure boundary and moment-order dependence}\label{subsec:asboundary}
Let $\lambda_\tau=1/(2z(\tau))$. For $\tau>0$, Lemma~\ref{lem:log} gives
\begin{equation}\label{eq:ellexplicit}
 \ell(\tau)=\frac12\log v_\tau+\frac{\log2+\psi(1/2)}2
 +\lambda_\tau\,{}_2F_2(1,1;3/2,2;-\lambda_\tau).
\end{equation}
From \eqref{eq:factors}, it is seen that $\ell(0)=0$.
In \eqref{eq:ellexplicit}, $\ell(\tau)$ is a
$\tau>0$ statement: as $\tau\to0^+$ its two terms diverge with
opposite signs while their sum tends to $0$.
The geometric-mean multiplier is $\mathcal G(\tau)=e^{\ell(\tau)}$.
By Theorem~\ref{thm:criteria}, $\mathcal G(\tau)<1$ is the exact almost-sure criterion.

In explicit form,
\[
 \mathcal G(\tau)=\sqrt{2v_\tau}\,
 \exp\!\left\{\frac{\psi(1/2)}2+
 \lambda_\tau\,{}_2F_2(1,1;3/2,2;-\lambda_\tau)\right\}.
\]

\begin{lemma}\label{lem:logweighted}
Let $L(z):=\ell(\tau(z))=-\tfrac12\log(1-z/K)+g(z)$ for $z\in(0,K)$, with $\tau(z)$ as in \eqref{eq:change}. Then
\begin{equation}\label{eq:Lode}
 4z^2L''(z)+(6z-2)L'(z)+D_K(z)=0,\qquad
 D_K(z)=\frac{K-K^2-(K+1)z}{(K-z)^2}.
\end{equation}
If $K>1$, then $D_K<0$ on $(0,K)$ and
\begin{equation}\label{eq:Lweighted}
 \left[z^{3/2}e^{1/(2z)}L'(z)\right]'
 =-\frac{z^{3/2}e^{1/(2z)}D_K(z)}{4z^2}>0.
\end{equation}
Also $L(0)=0$ and $L(z)\to+\infty$ as $z\to K$.
Moreover $\ell$ is right differentiable at $\tau=0$ with $\ell'(0+)=b(1-K)=b-\sigma^2/2$,
and $L'(0+)=(1/K-1)/2$, the latter negative when $K>1$.
\end{lemma}
\begin{proof}
From $L(z)=\ell(\tau(z))=-\tfrac12\log(1-z/K)+g(z)$, we have $g'(z)=L'(z)-1/[2(K-z)]$ and $g''(z)=L''(z)-1/[2(K-z)^2]$.
Substituting these into \eqref{eq:gode} leaves the coefficients of $L''$ and $L'$ unchanged and produces the zeroth-order term
$$
 D_K(z)
 =-\frac{2z^2}{(K-z)^2}-\frac{3z-1}{K-z}-1=\frac{K(1-K)-(K+1)z}{(K-z)^2},
$$
which is negative on $(0,K)$ when $K>1$, since then $K(1-K)<0$ while $-(K+1)z<0$.
For $I_0(z):=z^{3/2}e^{1/(2z)}$, a direct computation gives
\[
 \frac{I_0'(z)}{I_0(z)}=\frac3{2z}-\frac1{2z^2}
 =\frac{6z-2}{4z^2},\qquad
 (I_0(z)L'(z))'=-\frac{I_0(z)D_K(z)}{4z^2},
\]
which is positive on $(0,K)$ when $K>1$, that is, \eqref{eq:Lweighted}.
The initial values follow from \eqref{eq:gexp}--\eqref{eq:gdexp}.

Near $K$, uniformly for $K/2\leq z<K$,
the density $\phi_z(y-1)=(2\pi z)^{-1/2}e^{-(y-1)^2/(2z)}$ is bounded by $C$ on $|y|\leq1$
and by $Ce^{-cy^2}$ on $|y|>1$, with $c=c(K)>0$.
Hence $\bigl|\log|y|\bigr|\phi_z(y-1)$ is majorized by the integrable function
$C\bigl|\log|y|\bigr|\bigl(\mathbf1_{\{|y|\leq1\}}+e^{-cy^2}\mathbf1_{\{|y|>1\}}\bigr)$.
The dominated convergence theorem, applied as $z\to K$, gives $g(z)\to g(K)\in\mathbb R$,
finite because \eqref{eq:loghyper} evaluates it in closed form.
The term $-\tfrac12\log(1-z/K)\to+\infty$ then gives $L(z)\to+\infty$.

Finally, \eqref{eq:change} gives $z(\tau)/\tau=K(1-e^{-2b\tau})/\tau\to2bK$
as $\tau\downarrow0$, while $z(\tau)\downarrow0$. Hence, for $\tau>0$,
$$
 \frac{\ell(\tau)-\ell(0)}{\tau}
 =\frac{L(z(\tau))-L(0)}{z(\tau)}\,\frac{z(\tau)}{\tau}
 \longrightarrow L'(0+)\cdot2bK=b(1-K),
$$
which proves the asserted right differentiability.
\end{proof}

\begin{theorem}\label{thm:asboundary}
Assume $b>0$ and $\sigma^2>2b$, equivalently $K>1$.
The function $\ell$ has exactly one critical point $\tau_m$,
at which it attains a strict minimum with $\ell(\tau_m)<0$, and exactly one positive zero $\tau_{\mathrm{as}}^*>\tau_m$.
Moreover $\ell'<0$ on $(0,\tau_m)$ and $\ell'>0$ on $(\tau_m,\infty)$, in particular $\ell'(\tau_{\mathrm{as}}^*)>0$.
The following assertions hold.
(i) Almost-sure exponential stability is equivalent to $0<\tau<\tau_{\mathrm{as}}^*$.
(ii) $0<\tau_p^*<\tau_{\mathrm{as}}^*$ for every $0<p<p_{\max}$.
(iii) $\tau_{p_1}^*>\tau_{p_2}^*$ for every $0<p_1<p_2<p_{\max}$.
(iv) $\lim_{p\downarrow0}\tau_p^*=\tau_{\mathrm{as}}^*$.
(v) For every fixed $\tau>0$, $\ell(\tau)<0$ if and only if $q_p(\tau)<1$ for some $p>0$, and such a $p$ may be taken below $p_{\max}$.
\end{theorem}
\begin{proof}

We first establish the shape of $\ell$, and with it (i), by studying the logarithmic crossing of $L$.
By \eqref{eq:Lweighted}, $J_0=I_0L'$ is strictly increasing.
Since $L'(0+)=(1/K-1)/2<0$ and $L'$ is continuous on $(0,K)$, also $J_0$ is negative near zero.
Choose $0<a<c<K$ with $L(c)>L(a)$,
which is possible because $L(z)\to+\infty$ as $z\to K$.
The mean value theorem supplies $\xi\in(a,c)$ with
$L'(\xi)=(L(c)-L(a))/(c-a)>0$.
The intermediate value theorem and strict increase of $J_0$ then give a unique zero $z_\ell$ of $L'$.
As $I_0>0$, $L'<0$ on $(0,z_\ell)$, $L'>0$ on $(z_\ell,K)$, and $L''(z_\ell)=-D_K(z_\ell)/(4z_\ell^2)>0$.
Continuity at zero and strict decrease give $L(z_\ell)<L(0)=0$.
Thus there is a unique $z_{\mathrm{as}}^*\in(z_\ell,K)$ with $L(z_{\mathrm{as}}^*)=0$:
$L<0$ on $(0,z_{\mathrm{as}}^*)$ and $L>0$ on $(z_{\mathrm{as}}^*,K)$.
The increasing map \eqref{eq:change} sends $z_\ell$ to $\tau_m$, where $\ell(\tau_m)=L(z_\ell)<0$, and since $z'>0$ the sign of $\ell'$ is that of $L'(z(\tau))$, so $\ell'<0$ on $(0,\tau_m)$ and $\ell'>0$ on $(\tau_m,\infty)$.
It carries $z_{\mathrm{as}}^*$ to $\tau_{\mathrm{as}}^*$
and the signs of $L$ into those of $\ell$, so Theorem~\ref{thm:criteria} gives (i).
Since $L(z_{\mathrm{as}}^*)=0$, also $\ell(\tau_{\mathrm{as}}^*)=0$,
which fails the strict criterion $\ell<0$ of that theorem.
The stability set is therefore $(0,\tau_{\mathrm{as}}^*)$, whose supremum $\tau_{\mathrm{as}}^*$ is not attained.

Next we prove (ii) and (iii).
For $0<p<p_{\max}$ the hypothesis $K(1-p)>1$ of Theorem~\ref{thm:momentboundary} holds, so $\tau_p^*$ exists.
Theorem~\ref{thm:criteria} gives $\ell(\tau)<p^{-1}\log q_p(\tau)$ for every $\tau>0$ and $0<p<1$.
At $\tau=\tau_p^*$ this reads $\ell(\tau_p^*)<p^{-1}\log q_p(\tau_p^*)=0$,
hence $\tau_p^*<\tau_{\mathrm{as}}^*$ by the sign pattern established above.
For $0<p_1<p_2$, put $\theta=p_1/p_2\in(0,1)$ and $U=|F_\tau|^{p_2}$.
The variable $U$ is integrable and nonconstant. Strict concavity gives
\begin{equation}\label{eq:powerjensen}
 q_{p_1}(\tau)=\mathbb E U^\theta
 <(\mathbb E U)^\theta=[q_{p_2}(\tau)]^{p_1/p_2}.
\end{equation}
At $\tau=\tau_{p_2}^*$, \eqref{eq:powerjensen} implies $q_{p_1}(\tau_{p_2}^*)<1$.
The full sign characterization \eqref{eq:signpattern} therefore gives
$\tau_{p_2}^*<\tau_{p_1}^*$.

It remains to prove (iv) and (v), both of which rest on the first-order expansion of $q_p(\tau)$ in $p$.
For fixed $\tau>0$, Lemma~\ref{lem:log} gives
$q_p(\tau)=1+p\ell(\tau)+r_\tau(p)$ with $r_\tau(p)/p\to0$.
If $\ell(\tau)<0$, choose $p>0$ sufficiently small that
$|r_\tau(p)|\leq-\frac12p\ell(\tau)$. Then
$q_p(\tau)\leq1+\frac12p\ell(\tau)<1$.
The reverse implication follows from $\ell(\tau)<p^{-1}\log q_p(\tau)$ in Theorem~\ref{thm:criteria}, proving (v).
Since the estimate holds for every sufficiently small $p$, that $p$ may also be chosen below $p_{\max}$.
Since (iii) makes $\tau_p^*$ increase as $p\downarrow0$
while (ii) bounds it by $\tau_{\mathrm{as}}^*$, a limit $\bar\tau\leq\tau_{\mathrm{as}}^*$ exists.
For each fixed $T\in(0,\tau_{\mathrm{as}}^*)$, the preceding argument gives
$q_p(T)<1$ and hence $T<\tau_p^*$ for all sufficiently small $p>0$.
Hence $\bar\tau\geq T$ for every such $T$, and letting $T\uparrow\tau_{\mathrm{as}}^*$ proves (iv).
No uniform-in-$\tau$ expansion is used.
\end{proof}

\begin{remark}\label{rem:pzero}
The factor $q_0$ is identically one. Its order derivative, not its zero-order value, determines the logarithmic criterion.
At $\tau_{\mathrm{as}}^*$, strict Jensen gives $q_p(\tau_{\mathrm{as}}^*)>1$ for every $p>0$.
By continuity, for each fixed $p>0$ the inequality $q_p(\tau)>1$ also holds for periods immediately below $\tau_{\mathrm{as}}^*$.
Thus no fixed positive moment attains the entire almost-sure stability interval.
For $\Lambda_\tau(p)=\tau^{-1}\log q_p(\tau)$, one has
$\Lambda_\tau'(0)=\ell(\tau)/\tau$, an independent-multiplier instance of the classical exponent relation
\cite{Arnold1984,ArnoldOeljeklausPardoux1986}.
\end{remark}

\subsection{Small-order asymptotics of the moment boundary}\label{subsec:quantitative-smallorder}
\begin{corollary}\label{cor:smallorder}
Fix $b>0$ and $K>1$. Write $\tau_0=\tau_{\mathrm{as}}^*$ and
$V(\tau)=\operatorname{Var}(\log|F_\tau|)$. Then
\begin{equation}\label{eq:smallorder-gap}
 \tau_p^*=\tau_0-\frac{V(\tau_0)}{2\ell'(\tau_0)}p+O(p^2)
 \qquad(p\downarrow0).
\end{equation}
The ratio $V(\tau_0)/(2\ell'(\tau_0))$ is finite and strictly positive,
so $\tau_p^*<\tau_0$ for small $p>0$, the prime on $\ell$ denoting $\mathrm{d}/\mathrm{d}\tau$.
\end{corollary}
\begin{proof}

We first establish that $q_p(\tau)$ is jointly smooth in $(p,\tau)$,
with derivatives obtained by dominated differentiation.
Lemma~\ref{thm:gaussian} defines $q_p(\tau)$ for $p>-1$,
and the two-sided neighborhood is needed because every derivative below is taken at $p=0$.
Choose a compact interval $J\subset(0,\infty)$ containing $\tau_0$
in its interior and fix $0<\eta<1$,
so that on $J$ the mean $e^{b\tau}$ of $F_\tau$ is smooth
and its variance $v_\tau$ is bounded above and away from zero.
The law \eqref{eq:gaussianlaw} makes $F_\tau$ Gaussian,
with density $\rho_\tau(y)=\phi_{v_\tau}(y-e^{b\tau})$, and
$\partial_\tau^k\rho_\tau(y)=P_{k,\tau}(y)\rho_\tau(y)$,
where $P_{k,\tau}$ is a polynomial whose coefficients are bounded on $J$.
Consequently, there exist constants $C_k,c_k>0$ and an integer $m_k$ such that
\[
 |\partial_\tau^k\rho_\tau(y)|
 \le
 \begin{cases}
 C_k,& |y|\le1,\\
 C_k(1+|y|^{m_k})e^{-c_ky^2},& |y|>1.
 \end{cases}
\]
For $|p|\le\eta$ and every nonnegative integer $j$,
\[
 \int_0^1 y^{-\eta}|\log y|^j\,dy
 =\int_0^\infty e^{-(1-\eta)u}u^j\,du
 =\frac{j!}{(1-\eta)^{j+1}}<\infty.
\]
Since $|y|^p\le y^{-\eta}$ on $|y|\le1$ and $|y|^p\le|y|^{\eta}$ on $|y|>1$
when $|p|\le\eta$, this bound and the Gaussian tail dominate the integrand, and
\[
 \partial_p^j\partial_\tau^k q_p(\tau)
 =\int_{\mathbb R}|y|^p(\log|y|)^j\partial_\tau^k\rho_\tau(y)\,dy.
\]
The dominated convergence theorem gives continuity of the derivatives,
so $q_p>0$ makes $\kappa(p,\tau)=\log q_p(\tau)$ jointly smooth near $\{0\}\times J$.

We next evaluate $\kappa$ and its derivatives at $p=0$, and rewrite $\kappa$ without a factor $p^{-1}$ at the origin.
Since $q_0=1$, we have $\kappa(0,\tau)=0$, $\kappa_p(0,\tau)=\ell(\tau)$, and
\[
 \kappa_{pp}(0,\tau)
 =\left[\frac{\partial_p^2q_p(\tau)}{q_p(\tau)}
   -\left(\frac{\partial_pq_p(\tau)}{q_p(\tau)}\right)^2\right]_{p=0}
 =\mathbb E(\log|F_\tau|)^2-\ell(\tau)^2=V(\tau).
\]
Define $\Theta(p,\tau)=\int_0^1\kappa_p(sp,\tau)\,ds$.
Smoothness permits differentiation under the integral, and the fundamental theorem of calculus gives
$p\Theta(p,\tau)=\kappa(p,\tau)-\kappa(0,\tau)=\kappa(p,\tau)$.
At zero, $\Theta(0,\tau)=\ell(\tau)$ and $\Theta_p(0,\tau)=\int_0^1s\,\kappa_{pp}(0,\tau)\,ds=\frac12V(\tau)$.
Taylor's theorem with these values gives $\Theta(p,\tau)=\ell(\tau)+\frac p2V(\tau)+O(p^2)$, locally uniformly in $\tau$.

It remains to turn this expansion into \eqref{eq:smallorder-gap}:
because $\Theta(0,\tau_0)=\ell(\tau_0)=0$ and $\Theta_\tau(0,\tau_0)=\ell'(\tau_0)>0$, the implicit function theorem gives $\varepsilon_0,\delta>0$ and a unique smooth branch $\tau:(0,\varepsilon_0)\to(\tau_0-\delta,\tau_0+\delta)$ with $\Theta(p,\tau(p))=0$, $\tau(0)=\tau_0$, and
\[
 \Theta_p(0,\tau_0)+\Theta_\tau(0,\tau_0)\tau'(0)=0,
 \qquad
 \tau'(0)=-\frac{V(\tau_0)}{2\ell'(\tau_0)}.
\]
For small $0<p<p_{\max}$, continuity gives $\tau(p)>0$,
and the degenerate branch $\tau=0$ of $\Theta=0$ stays separate because $q_p(0)=1$ for every $p$ while $\tau_0>0$.
The identity $p\Theta=\kappa=\log q_p$ makes $\Theta(p,\tau(p))=0$ equivalent to $q_p(\tau(p))=1$,
so Theorem~\ref{thm:momentboundary} identifies $\tau(p)$ with its unique positive root $\tau_p^*$.
For a sufficiently small $\varepsilon>0$,
smoothness gives $\mathcal M=\sup_{|p|\le\varepsilon}|\tau''(p)|<\infty$, hence
$|\tau_p^*-\tau_0-\tau'(0)p|\le\frac12\mathcal M p^2$ for $0<p\le\min\{\varepsilon,\varepsilon_0\}$, which proves \eqref{eq:smallorder-gap}.
The variance is finite by domination and positive because $\log|F_{\tau_0}|$ is not almost surely constant, so $V(\tau_0)>0$ and $\ell'(\tau_0)>0$ move the boundary inward.
No uniformity as $K\downarrow1$ is claimed.

\end{proof}

The expansion quantifies how much admissible period is lost when a small positive moment order is imposed.
It locates the boundary only, so any selected period must still satisfy $q_p(\tau)<1$.

\section{Mao's sufficient rule and the scope of the boundaries}\label{sec:mao}
\subsection{Strict comparison with the polynomial sufficient bound}\label{subsec:majorant}
This section compares the exact intervals of Section~\ref{sec:boundaries}
with the polynomial sufficient rule of Mao \cite{Mao2016}:
the rule is strictly conservative, and the two restrictions behind those intervals cannot be dropped.

Put $Y=F_\tau-1=a+\sqrt vN$, where $a=e^{b\tau}-1$ and $v=v_\tau$. Then $F_\tau^2=1+u$ with $u=2Y+Y^2\geq-1$.
For $0<p<1$ put $\alpha=p/2\in(0,1/2)$. Taylor's integral remainder for $f(u)=(1+u)^\alpha$ is
$$
 f(u)-\sum_{j=0}^3\frac{f^{(j)}(0)}{j!}u^j
 =\frac{u^4}{3!}\int_0^1(1-s)^3 f^{(4)}(su)\,ds<0
 \quad(u>-1,\ u\ne0).
$$
Its fourth derivative $f^{(4)}(y)=\alpha(\alpha-1)(\alpha-2)(\alpha-3)(1+y)^{\alpha-4}$ is negative for $y>-1$,
 since $0<\alpha<1$ makes $\alpha$ positive and the other three factors negative,
  while the segment $y=su$, $0\le s\le1$, stays there and $u^4\ge0$.
The remainder is therefore negative for every $u>-1$ with $u\ne0$, and the endpoint $u=-1$,
where the majorized quantity vanishes, is checked separately:
\[
 \sum_{j=0}^3\frac{f^{(j)}(0)}{j!}(-1)^j
 =\frac{(1-\alpha)(2-\alpha)(3-\alpha)}6>0=f(-1).
\]
Hence the inequality holds on the whole range $u\geq-1$, and for $0<p<1$ it reads
\begin{equation}\label{eq:taylorbound}
 (1+u)^{p/2}\leq1+\frac p2u+\frac{p(p-2)}8u^2
 +\frac{p(p-2)(p-4)}{48}u^3\qquad(u\geq-1),
\end{equation}
with strict inequality except at $u=0$. The same majorant underlies \cite[eq.~(4.9)]{HighamMaoYuan2007} and \cite[eq.~(2.18)]{Mao2016}.

Collecting powers of $Y$ and using its Gaussian moments gives
\begin{equation}\label{eq:strictmajorant}
 q_p(\tau)<1+\mathcal H_p(\tau)\qquad(\tau>0),
\end{equation}
where
\begin{align}
 \mathcal H_p={}&pm_1+\frac{p(p-1)}2m_2+\frac{p(p-1)(p-2)}6m_3\notag\\
 &+\frac{p(p-2)(2p-7)}8m_4+\frac{p(p-2)(p-4)}8m_5
 +\frac{p(p-2)(p-4)}{48}m_6,\label{eq:H}
\end{align}
with $m_j=\mathbb EY^j=\sum_{i=0}^{\lfloor j/2\rfloor}\binom{j}{2i}a^{j-2i}v^i\frac{(2i)!}{2^ii!}$,
 since $\mathbb EN^{2i}=(2i)!/(2^ii!)$ and $\mathbb EN^{2i+1}=0$.

The majorant $\mathcal H_p$ coincides, up to the notation for the drift,
with $H^{(1)}+H^{(2)}$ of \cite[eqs.~(2.7)--(2.10), (2.18)--(2.21)]{Mao2016},
and \eqref{eq:strictmajorant} is strict because $Y$ is nondegenerate
and $u=0$ corresponds to the null set $Y\in\{0,-2\}$. All polynomial terms are integrable.

\begin{proposition}\label{prop:mao}
Suppose $b>0$ and $0<p<p_{\max}$, so that $\Delta_p>0$ and in particular $p<1$.
Then $\mathcal H_p$ has a smallest positive zero $\tau_{\mathrm M,p}$, and
\begin{equation}\label{eq:maocompare}
 \mathcal H_p(\tau)<0\quad(0<\tau<\tau_{\mathrm M,p}),\qquad
 0<\tau_{\mathrm M,p}<\tau_p^*.
\end{equation}
\end{proposition}
\begin{proof}

The expansions $a=b\tau+O(\tau^2)$ and $v=\sigma^2\tau+O(\tau^2)$ give
\[
 \mathcal H_p(0)=0,\qquad \mathcal H_p'(0+)=pb+\tfrac12p(p-1)\sigma^2=-\Delta_p<0.
\]
For large $\tau$ write $v=K(a^2+2a)$, so $a=e^{b\tau}-1\to\infty$ and $v$ is quadratic in $a$. By that closed form each $m_j$ has degree at most $j$ in $a$, and the coefficient of $a^6$ in $\mathcal H_p$ is
\[
 c_6=\frac{p(p-2)(p-4)}{48}(1+15K+45K^2+15K^3)>0,
\]
positive because $0<p<p_{\max}<1$ makes $p>0$ and $p-2$, $p-4$ negative.
Hence the leading term dominates and $\mathcal H_p(\tau)\to\infty$.
Continuity and $\mathcal H_p'(0+)<0$ give $0<\delta<R$
with $\mathcal H_p<0$ on $(0,\delta]$ and $\mathcal H_p(R)>0$.
The zero set $Z=\{t\in[\delta,R]:\mathcal H_p(t)=0\}$ is compact and nonempty,
and since no zero lies in $(0,\delta]$, its minimum $\tau_{\mathrm M,p}$ is the smallest positive zero.
If $0<t<\tau_{\mathrm M,p}$ had $\mathcal H_p(t)\geq0$,
then $t>\delta$ and $\mathcal H_p(\delta)<0\leq\mathcal H_p(t)$ would give a zero in $(\delta,t)$,
contradicting minimality. Thus $\mathcal H_p<0$ on $(0,\tau_{\mathrm M,p})$, and
\[
 q_p(\tau_{\mathrm M,p})<1+\mathcal H_p(\tau_{\mathrm M,p})=1
 \quad\Longrightarrow\quad \tau_{\mathrm M,p}<\tau_p^*
\]
by the complete sign characterization in Theorem~\ref{thm:momentboundary}.
\end{proof}

Both boundaries refer to the same equation and moment order, and
\[
 q_p(\tau)=1-\Delta_p\tau+O(\tau^2),\qquad
 1+\mathcal H_p(\tau)=1-\Delta_p\tau+O(\tau^2)\qquad(\tau\to0),
\]
so the majorant agrees with the exact multiplier to first order and departs from it at the second,
and the rule of \cite{Mao2016} certifies stability only on $(0,\tau_{\mathrm M,p})$,
a strict subset of $(0,\tau_p^*)$.
The width of that subset depends on the coefficients of $\mathcal H_p$,
and in the benchmark of Section~\ref{sec:computation} it exceeds a factor of fourteen, as \eqref{eq:improvement-ratio} records.

\subsection{Why the prescribed-moment hypothesis matters}\label{subsec:counterexample}
The condition $K(1-p)>1$ is examined first. The restriction $0<p<1$ is addressed at the end of this subsection.
Strictly below the former, the crossing equation changes its sign pattern, as Proposition~\ref{prop:tworoots} records.

\begin{proposition}\label{prop:tworoots}
Fix $0<p<1$ and $K_0=1/(1-p)$. There exist $1<K<K_0$ for which the equation $(1-z/K)^{-p/2}h_p(z)=1$ has at least two positive solutions in $(0,K)$.
\end{proposition}
\begin{proof}

Write $Q_{p,K}(z)=(1-z/K)^{-p/2}h_p(z)$. Corollary~\ref{cor:critical}
supplies at $K=K_0$ a root $\zeta\in(0,K_0)$ with $Q_{p,K_0}<1$ on $(0,\zeta)$.
Taking $z_0=\zeta/2$ gives $Q_{p,K_0}(z_0)<1$, which persists for those $K<K_0$ close to $K_0$, where $\Delta_p<0$. Choose one $K>1$. Then
\[
 Q_{p,K}(0+)=1,\qquad
 Q_{p,K}'(0+)=\frac p2\left[\frac1K-(1-p)\right]>0.
\]
Choose $\delta\in(0,z_0)$ and $z_1\in(z_0,K)$ so that
\[
 Q_{p,K}(\delta)>1>Q_{p,K}(z_0),\qquad
 Q_{p,K}(z_1)>1,
\]
where the latter choice uses $Q_{p,K}(z)\to\infty$ as $z\to K$.
The intermediate value theorem gives one root in each of the disjoint intervals
 $(\delta,z_0)$ and $(z_0,z_1)$, and the increasing inverse time map sends them to distinct positive periods.
\end{proof}

Since $\Delta_p<0$ in that regime, \eqref{eq:initialQ} now gives $Q_{p,K}'(0+)>0$,
so $Q_{p,K}$ exceeds one just right of the origin, falls below one between the two roots,
and exceeds one again beyond the second. The admissible periods therefore
form the window between them rather than the initial segment $(0,\tau_p^*)$
of Theorem~\ref{thm:momentboundary}, and for periods below this window the moment grows,
so shortening the observation interval past its lower end destabilizes.
For $p=0.4$, $b=1/50$, and $K=1.65<K_0$ the window is approximately $(0.1848,4.1660)$ in $\tau$.
These two roots exist only while $K$ remains above the tangency value at which $Q_{p,K}$ touches the level one,
a value that a numerical evaluation for $p=0.4$ puts near $K\approx1.4703$, with the roots merging at $z\approx0.1402$.
 Below that value $Q_{p,K}>1$ on $(0,K)$, so no period is stabilizing.
 The interval shape of that theorem is thus tied to the strict condition rather than to a root.

For $p\geq1$ it is forced as well: by \eqref{eq:gaussianlaw} and convexity of $y\mapsto|y|^p$,
$$
 q_p(\tau)=\mathbb E|F_\tau|^p\geq|\mathbb EF_\tau|^p=e^{pb\tau}>1\qquad(\tau>0),
$$
the strict inequality using $b>0$. Hence no order $p\geq1$ admits a stabilizing period.
Both restrictions are therefore intrinsic, and the analysis of Section~\ref{sec:boundaries} rests on them.

\section{Computation of sampling thresholds}\label{sec:computation}
\subsection{Certified bracketing and evaluation}\label{subsec:certified-procedure}
\subsubsection{Parameters and stability residuals}\label{subsec:computeinputs}
Given $b>0$ and $\sigma\ne0$, compute $K=\sigma^2/(2b)$, $v_\tau=K(e^{2b\tau}-1)$,
and $\lambda_\tau=1/[2K(1-e^{-2b\tau})]$. The criteria also require a coefficient check.
The moment boundary needs $0<p<1$ and $K(1-p)\geq1$, and the almost-sure boundary needs $K>1$.

At $K(1-p)=1$ the slope $\Delta_p$ vanishes and Corollary~\ref{cor:critical}
replaces the strict condition of Theorem~\ref{thm:momentboundary}.
The boundary stays positive and unique, and $Q_p(z)=1-\frac{p(p-1)(p-2)}4z^2+\mathcal O(z^3)$
makes the residual negative just right of the origin.
The bracketing below applies at equality as well, only with a flatter residual.

Write $z=K(1-e^{-2b\tau})$ for the variable of Section~\ref{sec:ode}. Then $1-z/K=e^{-2b\tau}$ and $v_\tau=z/(1-z/K)$,
so that $z$ is the scaled variance $e^{-2b\tau}v_\tau$ that enters $h_p$ in \eqref{eq:hdef}, while the variance itself is $v_\tau=z/(1-z/K)$.

The residual whose sign is to be certified is
\begin{equation}\label{eq:residuals}
 f(\tau)=\begin{cases}
 (2v_\tau)^{p/2}\dfrac{\Gamma((1+p)/2)}{\sqrt\pi}
 M(-p/2;1/2;-\lambda_\tau)-1,&\text{moment},\\[4pt]
 \dfrac{\log v_\tau-\gamma_E-\log2}{2}
 +\lambda_\tau\,{}_2F_2(1,1;3/2,2;-\lambda_\tau),&\text{almost sure}.
 \end{cases}
\end{equation}
The desired root is $\tau_p^*$ or $\tau_{\mathrm{as}}^*$, respectively.
Appendix~\ref{app:certification} turns the special-function series into certified
intervals $[\underline f(\tau),\overline f(\tau)]$. In particular,
\begin{equation}\label{eq:bracket-certificate}
 \overline f(\tau_L)<0<\underline f(\tau_R)
 \quad\Longrightarrow\quad \tau_L<\tau^*<\tau_R.
\end{equation}
The implication in \eqref{eq:bracket-certificate} uses the global sign pattern proved
in Theorems~\ref{thm:momentboundary} and \ref{thm:asboundary}. There $f<0$ on $(0,\tau^*)$ and $f>0$ on $(\tau^*,\infty)$,
with a single crossing. The endpoint signs therefore exclude every other zero instead of merely certifying existence,
and \eqref{eq:certified-sampling-bound} follows from them.

If the root-shape hypothesis fails, Theorem~\ref{thm:criteria}
can still be used as a test for a given fixed period, but it does not classify the whole stability set.

\subsubsection{Terminating bracketing and admissible sampling bounds}\label{subsec:workflow}
For the residual \eqref{eq:residuals} and a tolerance $\varepsilon>0$,
we use convergent enclosures from Appendix~\ref{app:certification}.
Accept a sign only when the entire interval excludes zero, and refine both truncation length and working precision.
At small $\tau$ the parameter $\lambda_\tau$ is large: at $\tau=0.1$ one has $\lambda_\tau=12.6389$,
the alternating series for the hypergeometric factor in \eqref{eq:loghyper} peaks at $7\times10^{2}$
but sums to $1.8\times10^{-1}$, so three to four digits are lost to cancellation and the working precision must allow for them.
\begin{enumerate}
\item \textit{Find a negative left endpoint.} Start at $t=1/b$, a scale of the order of the drift time.
The search only halves and doubles, so the starting point is immaterial. Refine $f(t)$ and $f(t/2)$
until one strict sign is certified. A negative probe supplies $\tau_L$.
Otherwise we take a certified positive probe $s\in\{t,t/2\}$, set $t=s/2$, and repeat.
\item \textit{Find a positive right endpoint.} Start at $t=\tau_L$ and refine $f(t),f(2t)$.
A positive probe supplies $\tau_R$. Otherwise take a certified negative probe $s\in\{t,2t\}$, set $t=2s$, and repeat. Thus

\[
 0<\tau_L<\tau_R,\qquad f(\tau_L)<0<f(\tau_R).
\]

\item \textit{Contract.} Refine at $c_1=(2\tau_L+\tau_R)/3$ and $c_2=(\tau_L+2\tau_R)/3$
until one strict sign is certified. Replace $\tau_L$ by a negative probe or $\tau_R$ by a positive probe.
The new width is at most $2/3$ of the old width. Continue until it is below $\varepsilon/2$.
\item \textit{Report.} Choose $h=10^{-d}<\min(\tau_L/2,\varepsilon/4)$, round the left endpoint down
and the right endpoint up to multiples of $h$, and certify their signs.
Each rounding displaces an endpoint by at most $h$ and the residual by at most $\|f'\|_\infty h$,
so the rounded pair is accepted only if this bound stays below the certified margin,
and otherwise $h$ is halved or the bracket contracted.
In the benchmark of Section~\ref{sec:examples} the margin at $\tau_L$ is $3.0\times10^{-8}$ against
$|f'|\approx3.2\times10^{-2}$, so $h=10^{-6}$ remains safe only
because the reported endpoints are already multiples of $h$.
The left endpoint stays positive and the width is below $\varepsilon/2+2h<\varepsilon$.
\end{enumerate}
Termination rests on the two endpoint limits. For the moment computation $f(0+)\leq0$,
with equality only at $K(1-p)=1$, where Corollary~\ref{cor:critical} makes $f$ negative just right of the origin,
and $q_p(\tau)\to\infty$ as $\tau\to\infty$ by \eqref{eq:qexplicit},
so $f$ is eventually positive.
For the almost-sure computation $\ell'(0+)=b(1-K)<0$ gives $f(0+)<0$,
and $\ell(\tau)\to\infty$ because $v_\tau\to\infty$
while $\lambda_\tau\to0$ and the hypergeometric factor tends to one.
Hence the left search, which halves $t$, reaches periods with a certified negative sign,
and the right search, which doubles $t$, reaches periods with a certified positive sign.
Each stage refines the enclosure until one sign covers the whole interval, contraction
 leaves width at most $(2/3)^m$ of the initial one after $m$ steps,
and the global sign pattern preserves strict signs under outward rounding.
A probe at $\tau^*$ certifies no sign, since its enclosure contains zero,
and the neighbouring probe is strictly signed, so the search continues from it.
Two distinct positive probes cannot both equal the single root $\tau^*$.

The certified left endpoint is a usable sampling bound:
\begin{equation}\label{eq:certified-sampling-bound}
 0<\tau\leq\tau_L\quad\Longrightarrow\quad
 \begin{cases}
 q_p(\tau)<1,&\text{for the moment computation},\\
 \ell(\tau)<0,&\text{for the almost-sure computation}.
 \end{cases}
\end{equation}
Because the sign at $\tau_L$ is strict, the period $\tau=\tau_L$ itself is admissible,
so equality is allowed in the design restriction \eqref{eq:certified-sampling-bound}.
The threshold $\tau^*$ is the supremum of the admissible periods and is not attained, because the criterion fails at $\tau^*$.

For periodic observations with a fixed cost $c_{\mathrm{obs}}>0$ per observation, define the long-run average sampling cost by
\begin{equation}\label{eq:sampling-cost}
 \mathcal C(\tau):=\lim_{T\to\infty}
 \frac{c_{\mathrm{obs}}\lfloor T/\tau\rfloor}{T}
 =\frac{c_{\mathrm{obs}}}{\tau},\qquad
 \mathcal C_*:=\inf_{0<\tau<\tau^*}\mathcal C(\tau)
 =\frac{c_{\mathrm{obs}}}{\tau^*}.
\end{equation}
The displayed limit follows from $\lfloor T/\tau\rfloor/T\to1/\tau$.
The infimum follows from strict decrease in $\tau$.
It is not attained, because $\tau^*$ itself is not admissible. The bracket in \eqref{eq:bracket-certificate} gives
\begin{equation}\label{eq:cost-enclosure}
 \frac{c_{\mathrm{obs}}}{\tau_R}<\mathcal C_*
 <\frac{c_{\mathrm{obs}}}{\tau_L}=\mathcal C(\tau_L),\qquad
 0<\mathcal C(\tau_L)-\mathcal C_*
 <\frac{c_{\mathrm{obs}}(\tau_R-\tau_L)}{\tau_L\tau_R}.
\end{equation}
Thus \eqref{eq:cost-enclosure} certifies both the infimal cost and the excess cost of the stable choice $\tau_L$. Refining the bracket makes this excess arbitrarily small, with $b$ and $\sigma$ fixed.

Furthermore, differentiating \eqref{eq:change} gives $\tau'(z)=1/[2b(K-z)]$, and

\begin{equation}\label{eq:zerror}
 \tau(z_R)-\tau(z_L)=\int_{z_L}^{z_R}\frac{du}{2b(K-u)}
 \leq\frac{z_R-z_L}{2b(K-z_R)}\quad(0<z_L<z_R<K).
\end{equation}

Thus $\tau$ is Lipschitz in $z$ on $[z_L,z_R]$ with constant $1/[2b(K-z_R)]$,
which diverges as $z_R\to K^-$, so the conditioning of the inversion degrades near $K$.

\subsubsection{Evaluation precision and outward rounding}\label{subsec:computepractice}
Compute $e^{2b\tau}-1$ and $1-e^{-2b\tau}$ using exponential-minus-one evaluations.
For a point value rounded to six places, verify that its entire enclosure lies inside one nearest-rounding cell.
For a very small boundary residual, multiply by a fixed positive scale, recorded with the certificate,
 before outward rounding. A safeguarded Newton step, specified by the final subsection of Appendix~\ref{app:certification}, may accelerate the contraction.
Admissibility is still decided only by the strict bracket.

\subsection{Numerical examples with admissible sampling bounds}\label{sec:examples}
Consider the fixed scalar model
\begin{equation}\label{eq:example}
 dX_t=0.02X_t\,dt+0.6296X_{k\tau}\,dB_t,\qquad k\tau<t\leq(k+1)\tau.
\end{equation}
The exact inputs are $b=1/50$, $\sigma=787/1250$, and $K=619369/62500=9.909904$.
Thus $p_{\max}\approx0.899091$ and $\Delta_{0.4}\approx0.039568$.

Every displayed value comes from the enclosures of Appendix~\ref{app:certification}.
The two certificates of Section~\ref{subsec:finite-certificates} use the finite
 sums $S_{12}^{q}$ and $S_{12}^{\ell}$ with the analytic tails $R_{12}^{q}<1.17\times10^{-13}$
 and $R_{12}^{\ell}<3.73\times10^{-18}$. All other quantities, including the coefficients of
 \eqref{eq:polycoeffs} and the six-place entries of Tables~\ref{tab:roots}--\ref{tab:designs},
  are evaluated at a working precision whose truncation error is below $10^{-100}$,
  and every decimal endpoint is evaluated by interval arithmetic independently of any preliminary root estimate.
   The accompanying code records exact inputs, enclosures, truncation indices, tails, and polynomial coefficients.

\subsubsection{Moment threshold and comparison with Mao's bound}\label{subsec:numfixed}
For $p=0.4$, Table~\ref{tab:roots} gives
\begin{equation}\label{eq:numbounds}
\begin{gathered}
2.324151<\tau_{0.4}^*<2.324152,\qquad
0.161161<\tau_{\mathrm M,0.4}<0.161162.
\end{gathered}
\end{equation}
Since $\tau_{0.4}^*>2.324151$ and $\tau_{\mathrm M,0.4}<0.161162$, the two enclosures give
\begin{equation}\label{eq:improvement-ratio}
 \frac{\tau_{0.4}^*}{\tau_{\mathrm M,0.4}}
 >\frac{2.324151}{0.161162}
 >14.421209,
\end{equation}
which compares the two boundaries of the identical equation at the identical moment order.

\begin{table}[tb]
\caption{Strict threshold enclosures for the exact rational inputs in \eqref{eq:example}.
The last row is Mao's sufficient bound of Proposition~\ref{prop:mao}, included for comparison, and not a threshold of the present model.}\label{tab:roots}
\centering
\begin{tabular}{lccc}
\toprule
Boundary & Order & Lower endpoint & Upper endpoint\\
\midrule
Moment $\tau_p^*$ & $0.1$ & 4.040505 & 4.040506\\
Moment $\tau_p^*$ & $0.2$ & 3.380472 & 3.380473\\
Moment $\tau_p^*$ & $0.4$ & 2.324151 & 2.324152\\
Moment $\tau_p^*$ & $0.6$ & 1.498800 & 1.498801\\
Moment $\tau_p^*$ & $0.8$ & 0.785685 & 0.785686\\
Almost sure $\tau_{\mathrm{as}}^*$ & --- & 4.825242 & 4.825243\\
Mao sufficient $\tau_{\mathrm M,p}$ & $0.4$ & 0.161161 & 0.161162\\
\bottomrule
\end{tabular}
\end{table}

The third row of Table~\ref{tab:signs} belongs to the majorant $\mathcal H_{0.4}$ of Proposition~\ref{prop:mao}:
its zero is Mao's sufficient bound $\tau_{\mathrm M,0.4}$, not $\tau_{0.4}^*$.
Proposition~\ref{prop:mao} already gives a smallest positive zero,
and for $p=0.4$ this can be re-derived algebraically,
without the continuity argument of that proof.
Set $a=e^{b\tau}-1$ and substitute $v=K(a^2+2a)$.
Exact arithmetic gives $\mathcal H_{0.4}/(0.4a)=\sum_{j=0}^5c_ja^j$ for $a>0$,
with the value at $a=0$ understood as the limit, where
\begin{equation}\label{eq:polycoeffs}
 \begin{alignedat}{3}
 c_0&=-\frac{1545607}{312500}\approx -4.945942\times10^0,&\quad
 c_1&=\frac{71657653921071}{48828125000}\approx 1.467549\times10^3, \\ 
 c_2&=\frac{3031993634294252431}{152587890625000}\approx 1.987047\times10^4,&\quad
 c_3&=\frac{533450757373558073}{19073486328125}\approx 2.796818\times10^4,\\ 
 c_4&=\frac{8423058360995763543}{610351562500000}\approx1.380034\times10^4, &\quad
 c_5&=\frac{2807686120331921181}{1220703125000000}\approx 2.300056\times10^3.
 \end{alignedat}
\end{equation}

For $P(a)=\sum_{j=0}^5c_ja^j$, the exact coefficients in \eqref{eq:polycoeffs} give
\begin{equation}\label{eq:polynomial-monotonicity}
 P(0)=c_0<0,\quad P(1)>0,\quad
 P'(a)=\sum_{j=1}^5j c_ja^{j-1}\geq c_1>0\quad(a\geq0).
\end{equation}
By \eqref{eq:polynomial-monotonicity}, $P$,
and therefore $\mathcal H_{0.4}$ under the increasing map $a=e^{b\tau}-1$, has exactly one positive zero.

\begin{table}[tb]
\caption{Outward endpoint residual enclosures.
Each row uses its own endpoint pair, printed in the second column,
and the positive scaling factor is $10^8$.
Rows one and two certify the brackets of \eqref{eq:numbounds}.
Row three certifies the bracket of $\tau_{\mathrm M,0.4}$,
Mao's sufficient bound, and not that of $\tau_{0.4}^*$.}\label{tab:signs}
\centering\small
\begin{tabular}{lccc}
\toprule
Residual $f$ & Endpoints & $10^8f$ at left & $10^8f$ at right\\
\midrule
$q_{0.4}-1$ & $(2.324151,2.324152)$ & $[-3.018014,-3.018013]$ & $[0.141554,0.141555]$\\
$\ell$ & $(4.825242,4.825243)$ & $[-0.674704,-0.674703]$ & $[6.244001,6.244002]$\\
$\mathcal H_{0.4}$ & $(0.161161,0.161162)$ & $[-4.120450,-4.120449]$ & $[0.016786,0.016787]$\\
\bottomrule
\end{tabular}
\end{table}

\subsubsection{From finite sums to admissible sampling periods}\label{subsec:finite-certificates}
The endpoint signs can already be seen with $N=12$. From \eqref{eq:moment-series-terms} and \eqref{eq:logseries}, let
\begin{equation}\label{eq:finite-sums}
 S_N^q:=P_p\sum_{n=0}^NT_n,\quad
 S_N^\ell:=\frac{\log v-\gamma_E-\log2}{2}
       +\sum_{n=1}^N(-1)^{n+1}\beta_n.
\end{equation}
Combining this with  \eqref{eq:momenttail}, \eqref{eq:logtail} and $R_N^q={P_pT_{N+1}}/{(1-\rho_N)}$, we have
\begin{equation}\label{eq:finite-sum-enclosures}
 S_N^q\leq q_p\leq S_N^q+R_N^q,
 \quad S_N^\ell-R_N^\ell\leq\ell\leq S_N^\ell+R_N^\ell.
\end{equation}
At the two moment endpoints, outward evaluation of the finite sums gives
\begin{equation}\label{eq:moment-finite-certificate}
 \begin{array}{c|c}
 \tau&S_{12}^q(\tau)-1\\ \hline
 2.324151&[-3.018025153,-3.018025152]\times10^{-8}\\
 2.324152&[1.41543181,1.41543182] \times10^{-9}
 \end{array}
 \qquad 0<R_{12}^q<1.17 \times 10^{-13}.
\end{equation}
Combining \eqref{eq:moment-finite-certificate} with \eqref{eq:finite-sum-enclosures}
 preserves both strict signs. At the two logarithmic endpoints,
\begin{equation}\label{eq:log-finite-certificate}
 \begin{array}{c|c}
 \tau&S_{12}^\ell(\tau)\\ \hline
 4.825242&[-6.747034657,-6.747034656]\times 10^{-9}\\
 4.825243&[6.244001901,6.244001902]\times 10^{-8}
 \end{array}
 \qquad 0<R_{12}^\ell<3.73 \times 10^{-18}.
\end{equation}
Symmetric tail enlargement in \eqref{eq:finite-sum-enclosures},
applied to \eqref{eq:log-finite-certificate}, again preserves the strict signs.
Theorems~\ref{thm:momentboundary} and \ref{thm:asboundary},
together with \eqref{eq:bracket-certificate}, yield these two brackets in Table~\ref{tab:roots}.
By \eqref{eq:certified-sampling-bound}, every $0<\tau\leq2.324151$ is exponentially stable in the $0.4$-th moment,
 and every $0<\tau\leq4.825242$ is almost surely exponentially stable.
 Finite-sum rounding errors are enclosed separately from the displayed analytic tails.

\subsubsection{Moment orders and the almost-sure boundary}\label{subsec:numas}
\begin{figure}[tb]
\centering
\includegraphics[width=\textwidth]{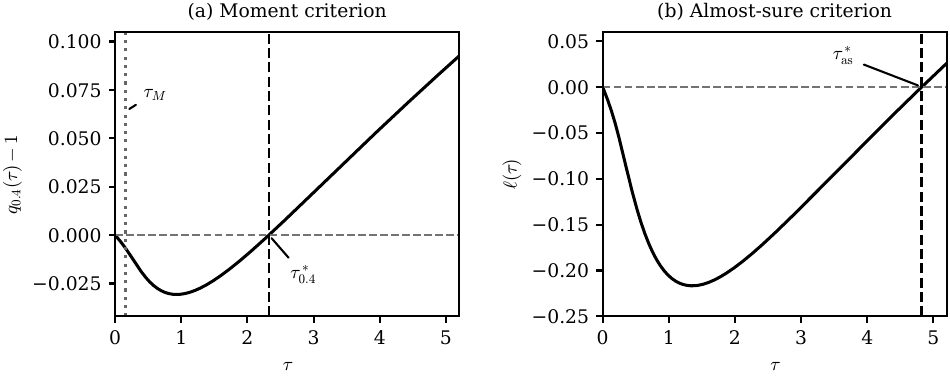}
\caption{Exact-factor curves for \eqref{eq:example}.
Dashed vertical lines mark the moment and almost-sure boundaries.
The dotted line in (a) marks Mao's sufficient boundary.
The line styles and labels remain distinct in black-and-white reproduction.
Curves illustrate the proved shape and do not replace the interval certificates.}\label{fig:thresholds}
\end{figure}

All five orders in Table~\ref{tab:roots} are below $p_{\max}$
and have the strict ordering of Theorem~\ref{thm:asboundary}.
The logarithmic threshold satisfies $4.825242<\tau_{\mathrm{as}}^*<4.825243.$
Figure~\ref{fig:thresholds} illustrates the analytical shapes.
The certificates are Tables~\ref{tab:roots}--\ref{tab:signs}.
Table~\ref{tab:designs} verifies selected periods.
At $\tau=0.2$, Mao's polynomial sufficient condition has ceased to apply
but the exact moment exponent is negative.
At $\tau=2.4$, the $0.4$-th moment grows while the process is almost surely exponentially stable.
At $\tau=5$, both exponents are positive. In particular $\tau=2.2$ satisfies $q_{0.4}(\tau)<1$.

\begin{table}[tb]
\caption{Direct stability verification at selected periods,
with $p=0.4$. Every displayed value has a verified nearest six-place rounding.}\label{tab:designs}
\centering\small
\begin{tabular}{rrrrrr}
\toprule
$\tau$ & $q_{0.4}(\tau)$ & $\ell(\tau)$ & $\mathcal H_{0.4}(\tau)$ & $\log q_{0.4}(\tau)/\tau$ & $\ell(\tau)/\tau$\\
\midrule
0.100000 & 0.995827 & -0.019157 & -0.001544 & -0.041818 & -0.191569\\
0.200000 & 0.991071 & -0.042480 & 0.002015 & -0.044843 & -0.212402\\
2.200000 & 0.996115 & -0.185209 & 1.869045 & -0.001769 & -0.084186\\
2.400000 & 1.002409 & -0.172713 & 2.333886 & 0.001002 & -0.071964\\
4.800000 & 1.080193 & -0.001748 & 15.102248 & 0.016071 & -0.000364\\
5.000000 & 1.086387 & 0.012024 & 16.971906 & 0.016571 & 0.002405\\
\bottomrule
\end{tabular}
\end{table}

\subsubsection{Two crossings outside the moment uniqueness regime}\label{subsec:numtwo}
For exact coefficients $b=1$, $\sigma=\sqrt{3.8}$, and $p=0.5$,
one has $K=1.9>1$ but $K(1-p)=0.95<1$. Independent interval evaluations give
\begin{equation}\label{eq:two-crossing-signs}
 q_{0.5}(0.001)\approx1.000024>1,\quad
 q_{0.5}(0.03)\approx0.999199<1,\quad
 q_{0.5}(0.1)\approx1.013932>1.
\end{equation}
The three numbers in \eqref{eq:two-crossing-signs} are displayed to six decimals,
while their signs are certified on the unrounded enclosures.
More precisely, the residual $q_{0.5}-1$ changes from positive to negative in $(0.015234,0.015235)$
and from negative to positive in $(0.056737,0.056738)$.
Continuity gives at least two positive roots, one in each disjoint bracket,
so this coefficient set realizes the mechanism of Proposition~\ref{prop:tworoots}.
No uniqueness claim within those brackets is needed.
The algebraic coefficient $\sqrt{3.8}$ is exact,
and the calculation uses its exact square $19/5$.

\section{Conclusion}\label{sec:conclusion}
The main difficulty in determining a sampling limit is to locate
where the stabilizing effect of the feedback ceases to balance the unstable drift.
Both the mean and the variance of the interval multiplier vary with the sampling period,
while the singular behavior of fractional powers and logarithms at the origin
complicates differentiation of their expectations.
Moving derivatives onto the Gaussian density gives differential identities
whose positive integrating factors control the sign changes of the relevant derivatives.
Together with endpoint information, this establishes a unique stability crossing
for the moment and almost-sure criteria under their respective coefficient conditions.
The resulting global analysis explains why the computed boundary is necessary as well as sufficient,
a conclusion that local expansions alone cannot provide.

Starting from the multiplier structure already present in Mao \cite{Mao2016},
the analysis identifies the conservatism introduced by polynomial majorization.
In the strict moment dissipation regime,
retaining the exact expectation gives a strictly larger admissible sampling interval
for the same drift, feedback gain, and moment order.
For one common coefficient set and fixed moment order,
the numerical comparison yields an upper bound more than fourteen times Mao's sufficient bound.
The thresholds thus quantify the observation frequency required by a chosen stability notion and,
for a fixed cost per observation, the corresponding infimum of sampling cost.
They provide a direct connection between the mechanism of stochastic stabilization and
the cost of implementing discrete observations.

Three limitations delimit the scope. The analysis is scalar, with
constant $b$ and $\sigma$ and state-independent multiplicative feedback. Vector
or state-dependent gains would change the heat-kernel representation of
Section~\ref{sec:ode}. When $K(1-p)<1$, the stability set need not be a single
interval, and Proposition~\ref{prop:tworoots} records a two-root window rather
than a complete classification. Finally, the certificates of
Section~\ref{sec:computation} are obtained at a fixed working precision.
Appendix~\ref{app:logtail} does not assert that the procedure terminates, or
succeeds, for every admissible input. Each of these is a natural direction for
further work.

\appendix
\section{The proof of Lemma \ref{thm:gaussian} }\label{proof:thm:gaussian}
Since the density function of $Y$ is positive and continuous at zero,
its upper and lower positive bounds in a sufficiently small neighborhood
make local integrability equivalent to $\int_0^\epsilon y^r\,dy<\infty$, that is, $r>-1$, while for $r\le-1$ those bounds force divergence.
Gaussian tails impose no additional restriction.
Since $f(y)+f(-y)=\frac{2e^{-\lambda}}{\sqrt{2\pi}d}e^{-y^2/(2d^2)}\cosh(\mu y/d^2)$ for the density $f$ of $Y$, folding the two half-lines gives
$$
 A_r(\mu,d)=\frac{2e^{-\lambda}}{\sqrt{2\pi}\,d}
 \int_0^\infty y^r e^{-y^2/(2d^2)}\cosh(\mu y/d^2)\,dy.
$$
Since
$\cosh(\mu y/d^2)=\sum_{n\geq0}\mu^{2n}y^{2n}/(d^{4n}(2n)!)$,
all summands are nonnegative. From this and Tonelli's theorem, we obtain
\begin{equation}\label{eq:foldedseries}
 A_r(\mu,d)=\frac{2e^{-\lambda}}{\sqrt{2\pi}\,d}
 \sum_{n=0}^\infty\frac{\mu^{2n}}{d^{4n}(2n)!}
 \int_0^\infty y^{r+2n}e^{-y^2/(2d^2)}\,dy.
\end{equation}
The substitution $u=y^2/(2d^2)$ evaluates each integral:
\[
 \int_0^\infty y^{r+2n}e^{-y^2/(2d^2)}\,dy
 =\frac12(2d^2)^{(r+2n+1)/2}\Gamma(n+a_r).
\]
Using $(2n)!=4^nn!(1/2)_n$ and $\Gamma(n+1/2)=\sqrt\pi(1/2)_n$, the $n$th summand of \eqref{eq:foldedseries} becomes
$$
\frac{2e^{-\lambda}}{\sqrt{2\pi}\,d}\,\frac{1}{2}(2d^2)^{(r+2n+1)/2}\frac{\mu^{2n}}{d^{4n}4^n}\frac{\Gamma(n+a_r)}{n!\,(1/2)_n}
 =(2d^2)^{r/2}e^{-\lambda}\frac{\lambda^n\Gamma(n+a_r)}{\sqrt\pi\,n!\,(1/2)_n},
$$
because $(2d^2)^{(r+2n+1)/2}=\sqrt2\,d\,2^nd^{2n}(2d^2)^{r/2}$ and $2^nd^{2n}\mu^{2n}/(d^{4n}4^n)=\lambda^n$.
Summing this expression over $n$ gives \eqref{eq:positive}.
Factoring out $\Gamma(a_r)$ then identifies $e^{-\lambda}M(a_r;1/2;\lambda)$.
Then the transformation identity \eqref{eq:kummertrans} of Lemma~\ref{lem:kummer},
with $1/2-a_r=-r/2$, gives \eqref{eq:absmoment}. Positivity follows since $\mathbb P(Y=0)=0$.
\section{The proof of Proposition \ref{prop:multiplier}}\label{proof:Prop2.2}
Since $\widehat X$ in \eqref{eq:model} is supplied by the solution itself,
 \eqref{eq:model} is a functional (path-dependent) It\^o equation, understood in integral form.
The construction below establishes existence, continuity, and pathwise uniqueness directly.

The deterministic-integrand It\^o integral $\int_0^s e^{-bu}\,dB_u^{(k)}$
in \eqref{eq:interval} has a continuous version, is centered Gaussian,
and has variance
$\operatorname{Var}\big(\int_0^s e^{-bu}\,dB_u^{(k)}\big)=(1-e^{-2bs})/(2b)$.
Brownian increments on disjoint deterministic intervals are independent,
and the increments after $t_k$ are independent of $\mathcal F_{t_k}$.
Independence first holds for finite collections of coordinates
and extends to the random continuous functions
because their Borel sigma-field is generated by rational-time evaluations.

Since the integrand in \eqref{eq:interval} is deterministic, each $F_s^{(k)}$ is
$\mathcal F_{t_k+s}$-adapted with continuous paths, and the construction uses only
the given $B$. The resulting process is therefore a strong solution.

Construct $X$ successively by \eqref{eq:interval}.
At every observation time the value is a finite product of Gaussian random variables,
each finite almost surely. The product itself is not Gaussian.
Independence gives the recursion and, for every $T<\infty$, the integrability bound
\begin{align*}
 \mathbb E|X_{t_{k+1}}|^2
 &=(\mu_\tau^2+v_\tau)\mathbb E|X_{t_k}|^2
 =|x_0|^2(\mu_\tau^2+v_\tau)^{k+1},\\
 \mathbb E\int_0^T|\sigma\widehat X_s|^2\,ds
 &\leq \sigma^2\tau|x_0|^2
 \sum_{k=0}^{\lfloor T/\tau\rfloor}(\mu_\tau^2+v_\tau)^k<+\infty.
\end{align*}

The integrating-factor product rule gives, on the $k$th interval,
$d\bigl(e^{-b(t-t_k)}X_t\bigr)=\sigma X_{t_k}e^{-b(t-t_k)}\,dB_t$,
so the constructed process satisfies the integral equation.
The interval endpoints agree, giving a global continuous adapted strong solution.

Both solutions equal $x_0$ at $t_0=0$. If two solutions agree at $t_k$, then
their held diffusion coefficients coincide on the next interval. Their difference
solves $dD_t=bD_t\,dt$, $D_{t_k}=0$, and is identically zero. Induction over $k$
proves pathwise uniqueness.
Finally, $\operatorname{Var}(F_s^{(k)})=\sigma^2e^{2bs}\int_0^s e^{-2bu}\,du
=\sigma^2(e^{2bs}-1)/(2b)$, proving \eqref{eq:gaussianlaw}.

\section{Certified series evaluation and safeguarded inversion}\label{app:certification}
\subsection{A positive moment series}\label{app:positive}
For $r>-1$, $v=d^2>0$, and $\lambda=\mu^2/(2v)$ the terms
\begin{equation}\label{eq:moment-series-terms}
 T_n=\frac{\lambda^n\Gamma(n+(1+r)/2)}{n!\Gamma(n+1/2)},\qquad
 P_r=(2v)^{r/2}e^{-\lambda}>0
\end{equation}
satisfy $T_0=\Gamma((1+r)/2)/\sqrt\pi$ and
\[
 \frac{T_{n+1}}{T_n}=\frac\lambda{n+1}\Bigl(1+\frac r{2n+1}\Bigr).
\]
If $\lambda=0$ only $T_0$ contributes. Otherwise,
for $n\geq N+1$, this ratio is bounded by $\rho_N=\lambda(N+2)^{-1}(1+r_+/(2N+3))$
with $r_+=\max(r,0)$, and $\rho_N<1$ once $N$ is large.
Then $T_{N+1+j}\leq T_{N+1}\rho_N^{j}$, and positivity of the series gives
\begin{equation}\label{eq:momenttail}
 P_r\sum_{n=0}^NT_n\leq A_r(\mu,d)
 \leq P_r\bigl(\sum_{n=0}^NT_n+\frac{T_{N+1}}{1-\rho_N}\bigr).
\end{equation}
For $r=p$, the remainder is $R_N^q=\frac{P_pT_{N+1}}{1-\rho_N}$.
Evaluate the finite expressions with outward interval arithmetic \cite{Arb2017}
and add $[0,\overline R_N^q]$ with $\overline R_N^q\geq R_N^q$.
Positivity permits this one-sided enlargement,
which covers both arithmetic and truncation error.

\subsection{The logarithmic series}\label{app:logtail}
Equation \eqref{eq:loghyper} and the value of $\psi(1/2)$ give
\begin{equation}\label{eq:logseries}
 \ell=\frac{\log v-\gamma_E-\log2}{2}
 +\sum_{n=1}^\infty(-1)^{n+1}\beta_n,\qquad
 \beta_n=\frac{\lambda^n}{2n(1/2)_n}.
\end{equation}
For $\lambda>0$ the ratio $\beta_{n+1}/\beta_n=\lambda n/[(n+1)(n+1/2)]$ is bounded by $\widetilde\rho_N:=\lambda/(N+3/2)$ for $n\geq N+1$, so $\beta_{N+1+j}\leq \beta_{N+1}\widetilde\rho_N^{j}$ and, once $\widetilde\rho_N<1$,
\begin{equation}\label{eq:logtail}
 \Bigl|\sum_{n=N+1}^\infty(-1)^{n+1}\beta_n\Bigr|
 \leq\frac{\beta_{N+1}}{1-\widetilde\rho_N}=:R_N^\ell.
\end{equation}
This is an absolute-tail estimate, so the terms need not decrease from $n=1$.
Enlarge the finite-sum interval symmetrically by an upper bound on the right-hand side.
Cancellation at large $\lambda$ requires higher working precision,
and a fixed finite precision is not asserted to certify all possible inputs.
If $\lambda=0$ the series and its tail vanish.

\subsection{A safeguarded derivative step}\label{app:newton}
For $v=v_\tau$ and $\lambda=\lambda_\tau$ one has $v'=\sigma^2e^{2b\tau}$ and
 $\lambda'=-{2b^2e^{-2b\tau}}/[\sigma^2(1-e^{-2b\tau})^2]$. The chain rule and \eqref{eq:kummerder} give
\[
 \frac{d}{d\tau}M(-p/2;1/2;-\lambda_\tau)
 =(-\lambda')(-p)M(1-p/2;3/2;-\lambda_\tau),
\]
and differentiating \eqref{eq:qexplicit} yields
\[
 (\log q_p)'=\frac p2\frac{v'}v
 +p\lambda'\frac{M(1-p/2;3/2;-\lambda)}{M(-p/2;1/2;-\lambda)}.
\]
The denominator is positive by Lemma~\ref{thm:gaussian}.
If a derivative interval excludes zero,
the proposal $\tau-\log q_p(\tau)/(\log q_p)'(\tau)$ may be accepted,
but only inside the middle third of the current bracket
and after a strict residual sign is certified within a finite evaluation budget.
Otherwise the two-probe contraction of Section~\ref{subsec:workflow} is used,
which preserves a uniform contraction and prevents an exact-root proposal from blocking termination.

\section*{Declarations}
The authors have used ChatGPT (OpenAI) to learn the properties of hypergeometric function and check the proof.


\end{document}